\documentclass[letterpaper]{article} 
\usepackage[preprint]{aaai2027}  
\usepackage[hyphens]{url}  
\usepackage{graphicx} 
\usepackage{natbib}  
\usepackage{caption} 
\usepackage{algorithm}
\usepackage{algorithmicx}
\usepackage{newfloat}
\usepackage{listings}
\DeclareCaptionStyle{ruled}{labelfont=normalfont,labelsep=colon,strut=off} 
\floatstyle{ruled}
\newfloat{listing}{tb}{lst}{}
\floatname{listing}{Listing}

\usepackage{booktabs}

\title{Algorithms for Parking and Dispatching Electric Buses}
\author{
    Michelle Döring,
    Lara Kursawe,
    Jurek Sander,
    George Skretas
}
\affiliations{
    Hasso Plattner Institute, 
    University of Potsdam, 
    Germany

    michelle.doering@hpi.de, 
    lara.kursawe@student.hpi.de, 
    jurek.sander@hpi.de,
    georgios.skretas@hpi.de
}

\usepackage{amsfonts}
\usepackage{amsmath}
\usepackage{amsthm}
\usepackage{algpseudocode}
\usepackage{complexity}
\usepackage{subcaption}
\usepackage{array}

\newtheorem{corollary}{Corollary}
\theoremstyle{definition}
\newtheorem{definition}{Definition}
\begin{document}

\maketitle

\begin{abstract}
Efficient depot management is essential for reliable public transport operations. It requires the assignment of arriving vehicles to parking positions in real time so that they can later be dispatched to scheduled trips.
The transition to electric bus fleets introduces additional operational challenges, as parking decisions must also account for charging infrastructure, battery state of charge, and charging time. Existing approaches address these constraints only partially and have mostly been evaluated only on artificial or relatively small datasets.

In this paper, we study the Electric Bus Dispatching Problem (EBDP), whose objective is to minimise the number of scheduled departures that cannot be served by a suitable vehicle. We develop a modular heuristic framework, along with an integer linear programming formulation, to provide benchmark solutions for evaluating heuristic performance. Our algorithms are assessed using real-world operational data from a German public transport company.

The proposed heuristics consistently produce optimal or near-optimal solutions. Furthermore, a small number of failures persist even when key resource constraints, such as depot parking capacity and charging rates, are substantially relaxed. Our analysis shows that these failures arise primarily from structural mismatches between vehicle arrivals and departure requirements rather than from physical depot limitations. These findings demonstrate that efficient real-time dispatching algorithms can maintain high service levels in electric bus depots while also providing new insights into the operational factors that limit depot performance.
\end{abstract}


\section{Introduction} \label{chap:intro}
As the demand for public transportation continues to rise \cite{hofmann2025personenverkehrsstatistik}, so does the complexity of managing transit systems. Transport operators frequently face budgetary restrictions while having to maintain high service quality at a reasonable cost \cite{desaulniers2007public}.
In daily operations, a bus depot dispatches a fixed fleet of vehicles to serve a predetermined timetable of scheduled trips. 
However, depot space is limited, and vehicles are typically parked in lanes following either last-in-first-out (LIFO) or first-in-first-out (FIFO) principles. 
Consequently, a poor parking decision may leave a vehicle blocked by others when it is scheduled to depart, potentially resulting in an unserved trip and financial penalties for the operator. 
Although depot parking and dispatching have been studied extensively \cite{zimmermann2000real,gallo2001dispatching,hamdouni2006dispatching,desaulniers2007public,azema2024constraint}, several important challenges remain insufficiently addressed.

The ongoing transition towards electric mobility has lead to the integration of electric buses into the fleets. These mixed fleets introduce additional constraints for depot management: electric buses must be assigned to parking spaces equipped with charging infrastructure, and charging takes substantially longer than refuelling a diesel bus. Consequently, parking decisions become closely intertwined with both charging availability and vehicle type.
These challenges are further compounded by the dynamic nature of depot operations. Delays, vehicle breakdowns, and other operational disruptions require parking and dispatching decisions to be revised on short notice, making fast solution methods essential in practice.
Consequently, a large part of the literature is not directly applicable to this setting \cite{rinaldi2018optimal, messaoudi2019electric, azema2024constraint}.
A further limitation of the existing literature concerns empirical evaluation. Most studies assess their algorithms using artificial benchmark instances \cite{cardonha2009set, azema2024constraint} or relatively small real-world datasets \cite{zimmermann2000real, gallo2001dispatching, hamdouni2006dispatching}. While the scarcity of publicly available operational depot data makes this understandable, it also limits the strength of the empirical evidence available on the performance of the evaluated approaches.

In this paper, we address these limitations by developing and adapting algorithms for depot management with heterogeneous bus fleets, particularly fleets that include electric buses, and evaluating them on extensive real-world datasets.
Our goal is to provide both algorithmic advances for managing such fleets and a comprehensive experimental assessment under realistic operating conditions.

\subsection{Our contribution}
We introduce a formal mathematical definition of the \textsc{Electric Bus Dispatching Problem (EBDP)} that captures the main constraints faced by modern bus depots. 
Based on this definition we develop six heuristic algorithms for the \textsc{EBDP} which can be divided into two classes, namely \textit{composed} and \textit{full} heuristics. 
Composed heuristics follow a two-stage approach: a \textit{matching} heuristic first assigns arriving buses to scheduled departures, and a \textit{parking} heuristic then assigns each bus to a parking position. Combining different matching and parking heuristics yields a modular family of composed approaches. In contrast, full heuristics integrate matching and parking decisions, treating them jointly rather than separately. 

Additionally, we formulate the EBDP as an integer linear program (ILP). While the ILP is computationally too expensive for real-time use, it enables us to compute lower bounds against which the heuristic algorithms can be evaluated. 

With this in hand, we test our heuristics on an extensive real-world dataset from a German public transport company spanning both single-day and multi-day depot operations.
In total, we select 27 single-day instances with up to 350 scheduled trips and 9 four-day instances with up to 1400 scheduled trips.
Although the data provides vehicle movements in and out of the bus depot, we must make several adjustments and assumptions to reconstruct missing technical parameters and establish a realistic operational setting that aligns with our model. 
These assumptions were established in consultation with our industry partner and aim to balance a realistic representation of depot operations with the practical simplifications needed for a feasible implementation. 

Our experiments show that one heuristic consistently finds optimal solutions for all single-day instances, whereas the other heuristics do so only occasionally. On the more challenging four-day instances, the results are less uniform: the same heuristic remains near-optimal on seven of nine instances but leaves almost (1\%) of departures unserved on the remaining two. Notably, this best-performing method is a composed rather than a full heuristic, demonstrating that a modular decomposition can produce high-quality solutions on the evaluated instances.

Interestingly, we observe a significant number of failures in four-day instances and specific single-day instances. To formally investigate the cause of these failures, we conduct experiments that test which of the following reasons is responsible in isolation: (i) charging speed and (ii) parking capacity.
Isolating each operational constraint in turn allows us to determine the actual bottlenecks within the depot.
Our experiments indicate that neither charging speed nor parking constraints are responsible for the residual failures.
We therefore conclude that these failures originate from the input data itself. In particular, our analysis indicates that the failures are due to type mismatches and artificial data. 

Together, these contributions provide both practical algorithms for electric bus depot management and one of the first large-scale empirical evaluations on real operational data.

\subsection{Related Work}
Vehicle routing and scheduling are important areas of operational research that have been extensively studied as closely related optimisation problems.
Bodin and Golden \citeyearpar{bodin1981classification} define a \textit{route} as a sequence of locations which a vehicle must traverse in order, and a \textit{schedule} as a sequence of locations together with an associated set of arrival and departure times. In particular, the task is considered a \textit{scheduling problem} when arrival times at nodes are fixed in advance, and a \textit{routing problem} when they remain unspecified.
In practice, these problems often arise in combination and are central to many real-world logistical applications \cite{bodin1981classification}.

Dantzig and Ramser \citeyearpar{dantzig1959truck} first address vehicle routing in form of the \textsc{Truck Dispatching Problem}, which they describe as a generalisation of the \textsc{Travelling Salesperson Problem (TSP)}. 
The objective involves finding optimal routes for a fleet of delivery trucks travelling between a terminal and a number of service stations in order to satisfy customer demands.
Clarke and Wright \citeyearpar{clarke1964scheduling} later generalise this concept into the widely studied \textsc{Vehicle Routing Problem (VRP)}, which addresses how to serve a geographically dispersed set of customers using a fleet with varying capacities \cite{braekers2016vehicle}. 
The primary objective is typically to minimise operational costs, such as total travel distance or the number of vehicles required.
As variations of the \textsc{VRP} have evolved to include a diverse set of real-world constraints \cite{eksioglu2009vehicle, braekers2016vehicle}, a broad array of solution methods have been proposed. 
These include exact algorithms, such as integer linear programming, dynamic programming, and branch-and-bound, as well as numerous heuristic approaches \cite{kulkarni1985integer, laporte1987exact, laporte2007you}.
Recently, research has expanded into the \textsc{Electric Vehicle Routing Problem (EVRP)}, which incorporates constraints relating to battery range and charging requirements \cite{schneider2014electric, lin2016electric, montoya2017electric, kucukoglu2021electric}.

Research into the \textsc{Vehicle Scheduling Problem (VSP)} began with the work of Dantzig and Fulkerson \citeyearpar{dantzig1954minimizing}, who introduced the \textsc{Tanker Scheduling Problem} to determine the minimum number of carriers required to meet a fixed transportation schedule. 
In its modern form, the \textsc{VSP} involves assigning vehicles to a given set of scheduled trips such that every trip is covered and all operational constraints are satisfied \cite{baita2000comparison}. The primary objective is to minimise a cost function, typically the fleet size or various operational costs like driven distance or waiting time \cite{bunte2009overview}.
A distinction is often made between the \textsc{Single Depot Vehicle Scheduling Problem (SD-VSP)} and the \textsc{Multiple Depot Vehicle Scheduling Problem (MD-VSP)}. While the former variant can be efficiently solved using minimum cost flow algorithms \cite{bunte2009overview}, the latter version is more complex and proven to be \NP-hard \cite{bertossi1987some}. 
Beyond these static versions, Li, Mirchandani, and Borenstein \citeyearpar{li2007vehicle} introduce the \textsc{Vehicle Rescheduling Problem (VRSP)} to address real-time disruptions, such as vehicle breakdowns, by rescheduling vehicles with minimum delay and operating costs.
As in the field of routing, researchers have recently extended scheduling problems to include electric fleets, thereby introducing energy-specific constraints, such as limited battery capacity and charging events \cite{reuer2015electric, wen2016adaptive, wu2022multi}.

While routing and scheduling optimise the operational activities occurring \textit{outside} the depot, these higher-level planning stages must ultimately be aligned with operations \textit{inside} the depot.
The schedules generated by the \textsc{VRP} and \textsc{VSP} dictate a sequence of arrivals and departures that the depot must accommodate. However, depot capacity is limited, and the physical arrangement of vehicles can create significant operational challenges. 
Often, specific vehicle types are required on particular routes, meaning that vehicles must not only be parked but also remain accessible for their scheduled departures \cite{desaulniers2007public}. 
In cases where this is not possible, the depot operator must either accept a vehicle \textit{type mismatch} or perform \textit{shunting} manoeuvres to reposition vehicles for their scheduled departures.

This dispatching and parking problem, specifically the challenge of simultaneously assigning trams to depot storage locations and subsequent round trips, was first addressed by Winter and Zimmermann \citeyearpar{zimmermann2000real}. 
The authors model depot parking tracks as LIFO stacks, assuming a static overnight environment where the first morning departure occurs only after the final arrival of the previous day.
They address two problems: the \textsc{Minimum Shunting Problem (MSP)}, which minimises the number of pairs of trams that need to be shunted, and the \textsc{Minimum Type Mismatch Problem (MTMP)}, which minimises the number of departures served by a tram of the wrong type.
They show that both problems are \NP-hard and propose binary programming models for exact solutions.
The authors argue that, in practice, the actual arrival order of trams may differ substantially from the scheduled arrival order, and propose several heuristic approaches that are suitable for online scenarios.
They evaluate these heuristics against optimal solutions using real-world and randomly generated instances of up to $46$ trams and $15$ stacks.

In a restricted variant where all trams are already parked, Blasum et al. \citeyearpar{blasum1999scheduling} consider whether an assignment of trams to departures without shunting movements exists. 
They show that even this simplified version of the problem is \NP-complete, but can be solved in polynomial time if the number of stacks is fixed. 
The authors derive a dynamic program and solve real-world instances containing up to $75$ trams and $19$ stacks.

Gallo and Di Miele \citeyearpar{gallo2001dispatching} address the \textsc{Bus Dispatching Problem (BDP)}, where depot tracks are modelled as FIFO lanes. 
Their objective is to maximise the number of arrivals and departures assigned to lanes, while simultaneously matching vehicles to trips in a way that avoids shunting movements.
Their model explicitly accounts for varying lane and vehicle lengths and can be extended to cases involving an overlap between arriving and departing vehicles.
The authors propose an integer linear programming model and solve it using a decomposition heuristic algorithm.
They apply this approach to real-world data with instances involving up to $77$ buses and $12$ lanes.

To better account for unforeseen changes in the actual arrival sequence, Hamdouni et al. \citeyearpar{hamdouni2006dispatching} focus on developing robust solutions for the bus dispatching problem by assigning block patterns to depots.  
In this block pattern, each lane accommodates at most two bus types, each grouped into a single contiguous block. 
They observe that, because reverse movement is prohibited within the FIFO lanes, all buses must leave and re-enter a lane if even one shunting manoeuvre is necessary. 
Consequently, their objective is to minimise the number of lanes requiring shunting movements rather than minimising the number of incorrectly positioned buses. 
They present an integer linear program and evaluate its performance on real-life instances of up to $144$ buses.
The authors further extend this work to a stochastic version, in which bus arrival times can deviate stochastically from their planned schedule \cite{hamdouni2007parking}.
They also propose a variation of assigning block patterns to depots that minimises the number of type mismatches \cite{hamdouni2007parking-01}. 

These approaches for the parking and dispatching of buses are also discussed in a survey on operations research literature by Desaulniers and Hickman \citeyearpar{desaulniers2007public}. 
The closely related \textsc{Train Unit Shunting Problem (TUSP)} involves the shunting of passenger train units in railway stations and was first introduced by Freling et al. \citeyearpar{freling2005shunting}.
In this scenario, trains can be decoupled into several shunt units prior to parking and later reassembled into complete trains upon departure. 
The problem consists of matching arriving and departing shunt units and assigning them to shunt tracks while minimising shunting costs, such as routing and penalty costs.
The authors show that the \textsc{TUSP} is \NP-hard.
Eggermont et al. \citeyearpar{eggermont2009hardness} present further complexity results and show that the \textsc{TUSP} remains \NP-hard even when track capacity is limited to three units.

Cardonha and Borndörfer \citeyearpar{cardonha2009set} define a multi-periodic variant of the bus dispatching problem that is characterised by weekly cyclic schedules. This is motivated by the fact that bus schedules typically repeat on a weekly basis.
They propose a set partitioning model with a column generation solution approach.
Their computational experiments evaluate randomly generated instances of up to 200 buses and 20 lanes.

Recently, Rinaldi et al. \citeyearpar{rinaldi2018optimal} introduced electric buses into the bus dispatching context, aiming to determine the optimal amount and sequence of vehicles required to serve all departures, while respecting battery constraints and minimising total operational costs.
However, their model does not consider the parking of buses at the depot.
In contrast, Messaoudi and Oulamara \citeyearpar{messaoudi2019electric} specifically incorporate parking by focusing on the simultaneous assignment of scheduled departures, parking positions, and charging schedules.
Their objective is to ensure that vehicles are parked without blocking each other while respecting energy limits, though they assume a homogeneous fleet and prioritise minimising both the total number of vehicles used and overall charging costs.

More closely aligned with our requirements, Azéma et al. \citeyearpar{azema2024constraint} propose a model that assigns electric buses to trips and lanes while scheduling charging events that satisfy FIFO parking constraints and battery limits.
Unlike our approach, however, their model assumes a uniform fleet of identical electric buses and imposes a global limit on the total depot power capacity.
Notably, they seek feasible solutions rather than optimising an objective function.
The authors propose a constraint programming model and assess its performance using both single-day and multi-day planning instances, with datasets containing up to 42 electric buses, 125 scheduled trips, and 42 parking positions across 6 lanes.

Aside from the work of Winter and Zimmermann \citeyearpar{zimmermann2000real}, little research has been dedicated to developing algorithms for depot parking that are suitable for online and real-time scenarios. 
Furthermore, many existing models rely on simplifying assumptions, treating vehicle fleets and lanes as uniform or assuming that arrival and departure windows do not overlap.
Lastly, computational experiments on real-world data often feature instances that are too small to accurately represent the operations of a modern depot.

\newcommand{\x}{x_{a,d}}
\newcommand{\y}{y_{a,p}}
\newcommand{\z}{z_{d,p}}

\section{Model and Problem} \label{chap:model}

We now introduce the mathematical model, building on the formulations of Winter and Zimmermann \citeyearpar{zimmermann2000real} and Azéma et al. \citeyearpar{azema2024constraint}. After establishing a general framework, we refine certain aspects to better reflect our specific operational setting before providing a formal definition of the problem.

\subsection{Model}
Our model operates over a discrete planning horizon $T = \{0, 1, \dots, t_{max}\}$, where each unit increment represents one minute.
Within this horizon, we represent the available \textit{energy} of a bus via the energy domain $E = [0,100] \subseteq \mathbb{R}$, where the \textit{energy level} $e \in E$ is expressed as a percentage of the vehicle's total energy capacity. 
Given an initial energy level $e_{start}$ at time $t_{start}$ and a constant charging rate $\lambda$, the \textit{charging function} $\sigma : T \times T \times E \times \mathbb{R} \to \mathbb{R}$ computes the charge of a bus at time $t_{end}$:
    \begin{equation*}
        \sigma(t_{start}, t_{end}, e_{start}, \lambda) = e_{start} + \lambda \cdot (t_{end} - t_{start}).
    \end{equation*}
The energy level $e$ of a bus after charging is the computed charge capped by its physical capacity:
$e = \min(100, \sigma(t_{start}, t_{end}, e_{start}, \lambda))$.
Our model assumes an identical charging function and energy capacities for all buses.

Energy usage is driven by the movement of vehicles: a bus's energy level depletes as it performs scheduled trips and recharges while stationary at the depot.
We represent these movements as two sets of events: the set of \textit{bus arrivals} $\mathcal{A}$, where each arrival $a \in \mathcal{A}$ is characterised by a distinct arrival time $t_a \in T$ and its initial energy level $e_a^{t_a} \in E$;
and the set of \textit{departing trips} $\mathcal{D}$, where each departure $d \in \mathcal{D}$ is characterised by a distinct departure time $t_d \in T$ and its energy requirement $e_d^{t_d} \in E$. For simplicity, we omit the time indices for energy levels when they are clear from the context.

Although elements of $\mathcal{A}$ and $\mathcal{D}$ are formally defined as temporal events, we use them interchangeably with the terms ``bus'' or ``vehicle'' throughout the text. In this context, an arrival $a$ refers to the specific bus entering the depot at time $t_a$, while a departure $d$ refers to the bus assigned to fulfil the trip scheduled at time $t_d$.
Consequently, the cardinality of the sets $\mathcal{A}$ and $\mathcal{D}$ does not represent the total number of unique physical buses in the system, as the same vehicle may cycle through the depot multiple times: arriving, parking, and then departing again to fulfil subsequent trips. The actual number of physical buses is typically lower than the total number of events. 
This circulation results in a chronologically interleaved sequence of overlapping arrivals and departures across the planning horizon.

Upon arrival, a bus must be assigned to a specific location within the depot infrastructure.
The depot is organised into several parking lanes containing sequential parking positions. 
We formally represent this as a set of \textit{lanes} $\mathcal{Q}$, where each lane $q \in \mathcal{Q}$ has a fixed physical length $\ell_q \in \mathbb{N}$ indicating the number of parking positions in that lane. 
We denote the set of \textit{all parking positions} as $\mathcal{P}$, with the total depot capacity given by $|\mathcal{P}| = \sum_{q \in \mathcal{Q}} \ell_q$. 
Each position $p \in \mathcal{P}$ is uniquely associated with a lane $q_p \in \mathcal{Q}$.
The subset of positions belonging to the same lane as $p$ is denoted by $\mathcal{P}_p \subseteq \mathcal{P}$.
For any two parking positions $p, p' \in \mathcal{P}$ within the same lane ($q_p = q_{p'}$), we say $p < p'$ if $p$ is physically located in front of $p'$, and $p \ge p'$, otherwise.
Operationally, lanes follow the first-in-first-out (FIFO) principle.
Vehicles enter lanes from the \textit{rear} and exit at the \textit{front}.
Upon entering a lane, a bus occupies the frontmost available parking position.
Specifically, it parks either immediately behind the current rearmost vehicle of that lane, or at the front of the lane if it is currently empty.
Once assigned, a bus occupies exactly one position and remains stationary until its next scheduled departure.
A bus can only park in a lane if there is remaining physical capacity. 
At any time $t \in T$, the available capacity of a lane $\kappa_q^t \in \mathbb{N}$ is defined as the number of vacant parking positions behind the rearmost vehicle. The time index is omitted if it is clear from the context. 
Following the definition of Winter \citeyearpar{winter2000online}, a lane is considered \textit{open} if it is non-empty and has remaining available capacity.

To ensure operational compatibility among buses, trips, and infrastructure, we define a set $\mathcal{C}$ of \textit{attribute categories}, which represent the type or specific characteristics of the various entities in the system. 
Each $c \in \mathcal{C}$ is a classification function that maps an entity to a value within a specific domain of attribute values. 
For example, a category ``fuel type'' could map entities to the domain $\{\text{electric}, \text{diesel}\}$.

\subsubsection{Model Specification.}
To better reflect the operational setting of our considered bus depot, we specify the model as follows.

We define the attribute categories $\mathcal{C} = \{f, s\}$ with:
\begin{align*}
    f &: \mathcal{A} \cup \mathcal{D} \cup \mathcal{Q} \cup \mathcal{P} \to \{\textit{electric},\ \textit{diesel}\} &\text{(fuel type)} \\
    s &: \mathcal{A} \cup \mathcal{D} \to \{\textit{small},\ \textit{large}\} &\text{(size category)}
\end{align*}
To improve the readability of the model and subsequent algorithms, we simplify the functional notation for attributes. 
The attribute value for any entity is denoted by the category variable subscripted by the entity name. 
For instance, $f_q$ denotes the fuel type of a lane $q \in \mathcal{Q}$, and $s_a$ denotes the size of an arrival $a \in \mathcal{A}$.

The fuel type $f$ determines the energy source required by a vehicle. For electric buses, the energy level refers to the \textit{state-of-charge} (SoC) of the battery.
In the context of infrastructure, the fuel type distinguishes between lanes equipped with electric chargers and those intended for diesel vehicles. 
However, for simplicity, the same attribute category $f$ is used for both.
We enforce strict fuel type compatibility, meaning an electric bus must be parked in a lane equipped with a charger, while diesel buses are restricted to lanes without one.
Conversely, the size attribute $s$ applies only to vehicles and trips. We assume that all lanes and parking positions can physically accommodate buses of any size.

For diesel buses, the refuelling process is assumed to occur immediately upon arrival outside the considered depot constraints. 
Consequently, we assume that all diesel buses have an initial energy level of $100\%$. 
Within this framework, diesel buses do not deplete their energy level and can fulfil the energy requirements for all scheduled diesel departures.

\subsubsection{Model Extensions}
Although the proposed model makes certain simplifying assumptions and is tailored to a specific operational context, its underlying framework can be extended to accommodate more complex and realistic depot configurations.
Currently, we only consider four types of buses and two types of lanes and parking positions. In terms of infrastructure, there may be varying parking spot sizes and more diverse lane topologies, such as last-in-first-out (LIFO) and bi-directional access lanes. Many depots also face precedence constraints \cite{hamdouni2006dispatching}. In this case, the depot contains intersecting lanes, where the occupancy of one lane directly restricts the accessibility of another. 
Considering more types of electric buses, each with an individual charging rate and absolute battery capacity in kWh, allows for more realistic charging scenarios. This is useful in scenarios where the fleet contains electric buses of varying ages, as older buses tend to have lower battery capacities and slower charging rates compared to newer models. 

\subsection{Problem}
Our primary goal is to minimise departure \textit{failures}. A failure occurs when a scheduled trip cannot be fulfilled because no compatible vehicle is available at the required departure time. To prevent such failures, arriving buses must be parked such that for every scheduled departure, there exists an assigned arrival positioned to exit its lane without being obstructed by other vehicles.

This can be viewed as two simultaneous assignment problems: parking the arriving vehicles and assigning them to departures. 
The assignment of arriving buses to scheduled departures is represented by the decision variable $\x$. If arrival $a \in \mathcal{A}$ is assigned to departure $d \in \mathcal{D}$, then $\x = 1$, otherwise, $\x = 0$. This assignment is subject to compatibility constraints, such as matching attributes and energy requirements, as well as temporal precedence, meaning that a bus must first arrive at the depot before it can be dispatched for a trip. 
An arrival can only be assigned to a departure if a feasible parking position is available for it. However, as there may be more incoming arrivals than scheduled departures, an arrival may be parked without being assigned to a departure. 
This parking allocation is defined by the variable $\y$. When $\y = 1$, the arrival $a$ is assigned to parking position $p \in \mathcal{P}$ within a lane, otherwise, $\y = 0$. This assignment must respect FIFO constraints, ensuring that vehicles parked in the same lane do not block one another when arriving or departing. 
Consequently, the corresponding parking position of a departure is determined by its assigned arrival and the parking position the arrival occupies.

Ultimately, these assignments must minimise departure failures. This is achieved by minimising the total number of unassigned departures or, equivalently, maximising the number of departures with an assigned arrival. Following the definition of Winter and Zimmermann \citeyearpar{zimmermann2000real}, we give a formal definition of the electric bus dispatching problem.

\begin{definition}[Electric Bus Dispatching Problem] \label{def:EBDP}
    The \textsc{Electric Bus Dispatching Problem (EBDP)} is characterised by the following instance and objective:
    \paragraph{Instance}
    A set $\mathcal{A}$ of arriving buses, 
    a set $\mathcal{D}$ of scheduled departures, 
    a set $\mathcal{P}$ of parking positions, 
    organised into a set of lanes $\mathcal{Q}$, 
    a fuel type mapping $f : \mathcal{A} \cup \mathcal{D} \cup \mathcal{Q} \cup \mathcal{P} \to \{\textit{electric},\ \textit{diesel}\}$,
    a size mapping $s : \mathcal{A} \cup \mathcal{D} \to \{\textit{small},\ \textit{large}\}$,
    and a charging rate $\lambda$.

    \paragraph{Objective}
    Find two partial assignments 
    $\pi_{X} : \mathcal{A} \to \mathcal{D}$ and 
    $\pi_{Y} : \mathcal{A} \to \mathcal{P}$, 
    represented by the binary assignment matrices 
    $X = (x_{a,d}) \in \{0,1\}^{|\mathcal{A}| \times |\mathcal{D}|}$ and 
    $Y = (y_{a,p}) \in \{0,1\}^{|\mathcal{A}| \times |\mathcal{P}|}$,
    where
    \begin{equation*}
        \pi_X(a) = d \iff \x = 1 \ \text{and} \ \pi_Y(a) = p \iff \y = 1,
    \end{equation*}
    \textbf{maximising} the number of assigned departures 
    \begin{equation*} 
    \max \enspace| {\{ d \in \mathcal{D} \mid \exists a \in \mathcal{A} : \pi_X(a) = d \} | }.
    \end{equation*}
    The assignments are subject to the following constraints.
    
    \begin{enumerate}
        \item \textbf{Cardinality.}
        The assignments must be injective and ensure that every departing bus was previously parked.
        \begin{align}
            &\forall a \in \mathcal{A},\ d, d' \in \mathcal{D} : \notag \\
                &\quad (x_{a,d}=1 \land x_{a,d'}=1) \implies d = d', \\
            &\forall d \in \mathcal{D},\ a, a' \in \mathcal{A} : \notag \\
                &\quad (x_{a,d}=1 \land x_{a',d}=1) \implies a = a', \\
            &\forall a \in \mathcal{A},\ p, p' \in \mathcal{P} : \notag \\
                &\quad (y_{a,p}=1 \land y_{a,p'}=1) \implies p = p', \\
            &\forall a \in \mathcal{A},\ d \in \mathcal{D} : \notag \\
                &\quad (x_{a,d} = 1) \implies \exists p \in \mathcal{P} : (y_{a,p} = 1).
        \end{align}        

        \item \textbf{Compatibility.}
        The assignments must respect operational and temporal constraints.
        \begin{align}
            &\forall a \in \mathcal{A} ,\ d \in \mathcal{D} : \notag \\
                &\quad (x_{a,d} = 1) \implies (f_a = f_d) \land (s_a = s_d) \notag \\
                &\qquad \land (t_a < t_d) \land (\sigma(t_a, t_d, e_a, \lambda) \ge e_d), \\
            &\forall a \in \mathcal{A} ,\ p \in \mathcal{P} : \notag \\
                &\quad (y_{a,p} = 1) \implies (f_a = f_p).
        \end{align}

        \item \textbf{Parking Consistency.}
        The parking assignments must be consistent with the FIFO principle within a lane.
        Let $a, a' \in \mathcal{A}$ with $t_{a'} < t_a$, and $p \in \mathcal{P},\ p' \in \mathcal{P}_p$ with $p' \ge p$.
        \begin{enumerate}
            \item \textit{Entry:} Arrival $a$ cannot reach position $p$ if an earlier arrival $a'$ parked on position $p'$ is blocking the path, unless $a'$ departs before $a$ arrives.
            \begin{align}
                &(y_{a,p} = 1 \land y_{a',p'} = 1) \implies \notag \\
                &\quad \exists d' \in \mathcal{D} : (x_{a',d'} = 1 \land t_{d'} < t_a).
            \end{align}

            \item \textit{Exit:} Arrival $a$ cannot depart from position $p'$ for trip $d$ if an earlier arrival $a'$ parked on position $p$ is blocking the exit, unless $a'$ departs before $a$ departs.
            \begin{align}
                &(y_{a,p'} = 1 \land y_{a',p} = 1 \land x_{a,d} = 1) \implies \notag \\
                &\quad \exists d' \in \mathcal{D} : (x_{a',d'} = 1 \land t_{d'} < t_d).
            \end{align}
        \end{enumerate}
    \end{enumerate}
\end{definition}

The \textsc{Electric Bus Dispatching Problem} generalises the \textsc{Minimum Shunting Problem (MSP)}, which was proven to be \NP-hard by Winter and Zimmermann \citeyearpar{zimmermann2000real}.
They demonstrate that the decision problem of finding a type-preserving and shunting-free assignment (denoted as \textsc{$0$-MSP}) is \NP-complete via polynomial reduction from \textsc{$3$-Dimensional Matching}.
If we consider a restricted instance of \textsc{EBDP} with only one lane type and relaxed electric constraints, finding a solution with zero failures becomes equivalent to finding the type-preserving, shunting-free assignment required in \textsc{$0$-MSP}. 
Furthermore, Blasum et al. \citeyearpar{blasum1999scheduling} demonstrate that even in a restricted variant of \textsc{MSP} where all vehicles are already parked, finding a feasible, shunting-free assignment is \NP-complete.
Notably, they prove that this problem remains \NP-complete even with only two vehicle types.
From these findings, we obtain the following corollary.
\begin{corollary}
    The \textsc{Electric Bus Dispatching Problem} is \NP-complete.
\end{corollary}

\section{Algorithms} \label{chap:algorithms}

We now present algorithms to solve the \textsc{Electric Bus Dispatching Problem}, which was introduced in Definition \ref{def:EBDP}. 
First, we propose an integer linear programming (ILP) formulation for finding exact solutions, followed by a heuristic framework and algorithms.

\subsection{Integer Linear Program} \label{sec:ExactAlgorithms}
We define three kinds of binary decision variables for our integer linear program. 
Similarly to Definition \ref{def:EBDP}, variable $\x$ assigns an arrival to a departure, while $\y$ assigns an arrival to a parking position.
To simplify the model and constraints, we introduce a third decision variable $\z$, which maps a departure to a parking position.
This variable indicates the specific parking position a departing bus was previously parked in.
To reduce the size of the model, we only define variables for feasible assignments as follows.

For arrival $a \in \mathcal{A}$ and departure $d \in \mathcal{D}$, such that $f_a = f_d$, and $s_a = s_d$, and $t_a < t_d$, and $\sigma(t_a, t_d, e_a, \lambda) \ge e_d$, we define,
\begin{align*}
    \x &:= 
    \begin{cases} 
        1, & \text{if arrival $a$ and departure $d$ are matched}, \\ 
        0, & \text{otherwise}. 
    \end{cases} \\
\intertext{For arrival $a \in \mathcal{A}$ and position $p \in \mathcal{P}$, such that $f_a = f_p$, we define,}
    \y &:= 
    \begin{cases} 
        1, & \text{if arrival $a$ is assigned to parking position $p$}, \\ 
        0, & \text{otherwise}. 
    \end{cases} \\
\intertext{For departure $d \in \mathcal{D}$ and position $p \in \mathcal{P}$, such that $f_d = f_p$, we define,}
    \z &:= 
    \begin{cases} 
        1, & \text{if departure $d$ is assigned to parking position $p$}, \\ 
        0, & \text{otherwise}. 
    \end{cases}
\end{align*}

The objective is to maximise the number of departures with an assigned arrival.
\begin{align}
\max \sum_{a \in \mathcal{A}} \sum_{d \in \mathcal{D}} \x
\label{eq:objective}
\end{align}

We establish several sets of constraints based on those outlined in Definition \ref{def:EBDP}.
\begin{enumerate}
    \item \textbf{Cardinality.}
    At most one departure can be assigned to each arrival, and vice versa. Additionally, each arrival and departure can be assigned to at most one parking position. The converse, however, does not hold, as multiple arrivals and departures can be assigned to the same parking position, as long as their parking intervals do not overlap. This will be enforced later by the parking constraints.
    \begin{align}
        \sum_{d\in\mathcal{D}} \x &\le 1 
        &&\forall
            a \in \mathcal{A}, 
        \label{eq:dep_per_arr}\\
        \sum_{a\in\mathcal{A}} \x &\le 1 
        &&\forall
            d \in \mathcal{D}, 
        \label{eq:arr_per_dep}\\
        \sum_{p\in\mathcal{P}} \y &\le 1 
        &&\forall
            a \in \mathcal{A},
        \label{eq:spot_per_arr}\\
        \sum_{p\in\mathcal{P}} \z &\le 1 
        &&\forall
            d \in \mathcal{D}. 
        \label{eq:spot_per_dep}
    \end{align}

    \item \textbf{Compatibility.}
    As we already restrict the variables to include only feasible assignments, there is no further need for compatibility constraints.

    \item \textbf{Assignment Consistency.} 
    With the introduction of a new variable, we must now establish a consistent allocation of arrivals and departures to parking positions.
    Constraint \eqref{eq:x_implies_y} ensures that a departure is only matched to an arrival if the arrival has an assigned parking spot. 
    Similarly, constraint \eqref{eq:z_implies_x} enforces that a departure is only assigned to a parking spot if it is matched to an arrival. 
    Lastly, constraint \eqref{eq:xy_imply_z} ensures that matched arrivals and departures occupy the same parking spot. 
    \begin{align}
        \sum_{d \in \mathcal{D}} \x &\le \sum_{p \in \mathcal{P}} \y
        &&\forall
            a \in \mathcal{A},
        \label{eq:x_implies_y}\\
        \sum_{p \in \mathcal{P}} \z &\le \sum_{a \in \mathcal{A}} \x
        &&\forall
            d \in \mathcal{D},
        \label{eq:z_implies_x}\\
        \x + \y &\le \z + 1
        &&\forall
            a \in \mathcal{A} ,\
            d \in \mathcal{D} ,\
            p \in \mathcal{P}.
        \label{eq:xy_imply_z}
    \end{align}

    \item \textbf{Parking Consistency.}
    Parking assignments within a lane must adhere to the FIFO principle, meaning that neither arrivals nor departures should be blocked when entering and exiting a lane. Recall that vehicles enter lanes from the rear and exit at the front.
    \begin{enumerate}
    \item \textit{Entry:}
    Arrival $a$ can only reach parking spot $p$ if the access path from the rear of the lane is clear. Specifically, all positions $p'$ located behind $p$ ($p' \ge p$) in the same lane must be free of blocking vehicles. This means that for each \textit{earlier} arrival $a' \in \mathcal{A}_{< t_a}$ occupying one of those positions, there must exist a \textit{corresponding earlier} departure $d' \in \mathcal{D}_{< t_a}$.
    \begin{align}
        &\sum_{\substack{p' \in \mathcal{P}_p \\ p' \ge p}}
        \left(\sum_{a' \in \mathcal{A}_{< t_a}} \!\!\! y_{a',p'} - \sum_{d' \in \mathcal{D}_{< t_a}} \!\!\! z_{d',p'} \right) \notag\\
        &\quad\le |\mathcal{A}| \cdot (1 - \y)
        \quad \forall\, a \in \mathcal{A},\ p \in \mathcal{P}, \label{eq:blocking_arr_spots}\\
        &\text{where } \mathcal{A}_{< t_a} := \{a' \in \mathcal{A} \mid t_{a'} < t_a\} \notag\\
        &\text{and } \mathcal{D}_{< t_a} := \{d' \in \mathcal{D} \mid t_{d'} < t_a\}. \notag
    \end{align}

    \item \textit{Exit:}
    Analogously, departure $d$ (matched with arrival $a$) can only exit from position $p$ if the path toward the front of the lane is unobstructed. 
    Any vehicle $a' \in \mathcal{A}_{< t_d}$ parked in a position $p' < p$ must be assigned to a departure $d' \in \mathcal{D}_{< t_d}$ that is scheduled to leave earlier than $d$.
    \begin{align}
        &\sum_{\substack{p' \in \mathcal{P}_p \\ p' < p}}
        \left(\sum_{a' \in \mathcal{A}_{< t_d}} \!\!\! y_{a',p'} - \sum_{d' \in \mathcal{D}_{< t_d}} \!\!\! z_{d',p'} \right) \notag\\
        &\quad\le |\mathcal{A}| \cdot (1 - \z)
        \quad \forall\, d \in \mathcal{D},\ p \in \mathcal{P}, \label{eq:blocking_dep_spots}\\
        &\text{where } \mathcal{A}_{< t_d} := \{a' \in \mathcal{A} \mid t_{a'} < t_d\} \notag\\
        &\text{and } \mathcal{D}_{< t_d} := \{d' \in \mathcal{D} \mid t_{d'} < t_d\}. \notag
    \end{align}
    \end{enumerate}
\end{enumerate}
The objective function and constraints allow, but do not enforce, parking of unmatched arrivals. 
In practice, every bus entering the depot must be physically placed somewhere, regardless of whether it is assigned to a subsequent departure. However, to reduce computational complexity, we treat the parking of unmatched arrivals as optional in this formulation.
Should this behaviour be desired nonetheless, constraint \eqref{eq:spot_per_arr} can be adjusted as follows.
\begin{equation}
\sum_{p\in\mathcal{P}} \y = 1 \quad \forall a \in \mathcal{A}.
\end{equation}

To provide a comprehensive overview, we compile the objective and constraints into the following complete formulation.
\begin{definition}[\textsc{EBDPLIN}]
\label{def:ebdplin}
{
\setcounter{equation}{0}
\setlength{\belowdisplayskip}{5pt}
\setlength{\belowdisplayshortskip}{5pt}
\setlength{\abovedisplayskip}{6pt}
\setlength{\abovedisplayshortskip}{0pt}

The \textsc{Electric Bus Dispatching Problem (EBDP)} is modelled as the following integer linear program \textsc{EBDPLIN}:
\begin{align}
\intertext{maximise}
\quad &\sum_{a \in \mathcal{A}} \sum_{d \in \mathcal{D}} \x \\
\intertext{subject to}
&\sum_{d\in\mathcal{D}} \x \le 1 
    &&\forall
        a \in \mathcal{A}\\
&\sum_{a\in\mathcal{A}} \x \le 1 
    &&\forall
        d \in \mathcal{D}\\
&\sum_{p\in\mathcal{P}} \y\le 1 
    &&\forall
        a \in \mathcal{A}\\
&\sum_{p\in\mathcal{P}} \z \le 1 
    &&\forall
        d \in \mathcal{D}\\
&\sum_{d \in \mathcal{D}} \x \le \sum_{p \in \mathcal{P}} \y
    &&\forall
        a \in \mathcal{A}\\
& \sum_{p \in \mathcal{P}} \z \le \sum_{a \in \mathcal{A}} \x
    &&\forall
        d \in \mathcal{D}\\
&\x + \y \le \z + 1
    &&\forall
        a \in \mathcal{A},
        d \in \mathcal{D},
        p \in \mathcal{P}
\end{align}
\begin{align}
&\sum_{\substack{p' \in \mathcal{P}_p :\\ p' \ge p}}
\left(\sum_{a' \in \mathcal{A}_{< t_a}} \!\!\! y_{a',p'} - \sum_{d' \in \mathcal{D}_{< t_a}} \!\!\! z_{d',p'} \right) \notag\\
&\quad\le |\mathcal{A}| \cdot (1 - \y)
    \quad\forall\, 
        a \in \mathcal{A},\ 
        p \in \mathcal{P}\\
&\sum_{\substack{p' \in \mathcal{P}_p :\\ p' < p}}
\left(\sum_{a' \in \mathcal{A}_{< t_d}} \!\!\! y_{a',p'} - \sum_{d' \in \mathcal{D}_{< t_d}} \!\!\! z_{d',p'} \right) \notag\\
&\quad\le |\mathcal{A}| \cdot (1 - \z) 
    \quad\forall\, 
        d \in \mathcal{D},\ 
        p \in \mathcal{P}
\intertext{where}
&\mathcal{A}_{< t_a} := \{a' \in \mathcal{A} \mid t_{a'} < t_a\}, \nonumber\\
&\mathcal{D}_{< t_a} := \{d' \in \mathcal{D} \mid t_{d'} < t_a\}, \nonumber\\
&\mathcal{A}_{< t_d} := \{a' \in \mathcal{A} \mid t_{a'} < t_d\}, \nonumber\\
&\mathcal{D}_{< t_d} := \{d' \in \mathcal{D} \mid t_{d'} < t_d\}. \nonumber
\end{align}}
\end{definition}
\textsc{EBDPLIN} consists of $\mathcal{O}(|\mathcal{A}|\cdot|\mathcal{D}| + |\mathcal{A}|\cdot|\mathcal{P}| + |\mathcal{D}|\cdot|\mathcal{P}|)$ variables and $\mathcal{O}(|\mathcal{A}|\cdot|\mathcal{D}|\cdot|\mathcal{P}|)$ constraints.
The complexity of the latter is primarily driven by the Assignment Consistency constraint \eqref{eq:xy_imply_z}, which must account for every valid combination of arrivals, departures, and parking positions to synchronise the matching and parking sub-problems.
This reflects the inherent complexity of the \textsc{Electric Bus Dispatching Problem}.

\subsection{Heuristic Algorithms} \label{sec:Heuristics}
Given the computational complexity of the \textsc{EBDPLIN} model, finding optimal solutions for large-scale instances is not feasible for real-time depot management. 
To address this, we propose a new modular heuristic framework designed to follow the operational workflow of a depot.

The framework classifies heuristics into three categories: 
\textit{Matching Heuristics} focus exclusively on pairing an incoming arrival with a scheduled future departure.
\textit{Parking Heuristics} take a pre-existing arrival-departure pair and find a feasible parking position in the depot. 
To generate a complete assignment, a Matching Heuristic must be sequentially paired with a Parking Heuristic to form a \textit{Composed Heuristic}. 
This ``plug-and-play'' architecture allows for the evaluation of different strategy combinations in order to determine which performs best under specific depot configurations.
\textit{Full Heuristics} are separate from the Composed Heuristics and solve the matching and parking problems simultaneously, integrated in a single-stage process.

The primary objective across all heuristics is to minimise the number of scheduled departure trips that cannot be served (failures), while enforcing the physical and operational constraints of the depot.
Each algorithm described in the following sections outlines the core logic that is iterated for every new bus arrival at the depot after a journey has been completed. 
In contrast to the ILP, the heuristics do enforce the parking of unmatched arrivals if the depot capacity allows it, reflecting the realistic operational requirements within the depot.

We assume that the sets of arrivals $\mathcal{A}$ and departures $\mathcal{D}$ are sorted chronologically by their respective timestamps.
We further assume a dynamic environment in which buses vacate their position in the lane when departing for scheduled trips. 
Note that vehicles parked behind the departing bus do not shift forward in the lane after a departure. This means that more space only becomes available if the rearmost bus in a lane departs.

\subsection{Composed Heuristics} \label{sec:composed_heuristics}
The Composed Heuristics follow a sequential approach, first executing a Matching Heuristic for all incoming arrivals $a \in \mathcal{A}$, followed by a Parking Heuristic.
The total number of failures is determined by the final count of unassigned departures $d \in \mathcal{D}$.

\subsubsection{Matching Heuristics} \label{sec:matchers}
Matching Heuristics define the strategy for pairing arriving buses with scheduled departures.
They satisfy operational constraints, such as matching attributes and fulfilling energy requirements, while maintaining the feasibility of the subsequent parking process.
Upon the arrival of a bus at the depot, the heuristic identifies an upcoming trip that this bus can realistically perform.


\newcommand{\algorithmicinput}{\textbf{Input:}}
\newcommand{\Input}{\item[\algorithmicinput]}

\newcommand{\algorithmicoutput}{\textbf{Output:}}
\newcommand{\Output}{\item[\algorithmicoutput]}

\algnewcommand\algorithmicforeach{\textbf{for each}}
\algdef{S}[FOR]{ForEach}[1]{\algorithmicforeach\ #1\ \algorithmicdo}

For each arriving bus, the \textit{Greedy Matcher} (Algorithm \ref{alg:matching-greedy}) identifies the earliest unassigned departure of the same type, for which the arrival meets the energy requirement. 
In cases where no departure is feasible, the arrival is paired with a dummy departure $d_\infty$. This allows the bus to be processed by the Parking Heuristics, effectively treating it as a long-term stay with no scheduled exit.

The \textit{Batch Matcher} (Algorithm \ref{alg:matching-batched}) extends the greedy logic by introducing a ``look-ahead'' window for electric buses. 
Instead of immediately matching the first valid departure, the algorithm evaluates a batch of the next $b$ feasible departures to find the most efficient pairing.
For electric buses, the algorithm minimises the energy surplus, which is the difference between the predicted SoC of the bus at departure and the energy requirement for the assigned trip. 
By selecting the trip resulting in less excess energy, the algorithm ensures that vehicles with fuller batteries are reserved for later, higher-energy departures. 
This prevents a full battery from being ``wasted'' on a short trip, which would otherwise leave a bus with a low battery unable to cover a long route later that day.
For diesel buses, the algorithm behaves similarly to the Greedy Matcher and assigns the earliest feasible departure.
\begin{algorithm}[h!]
    \caption{Greedy Matcher.} \label{alg:matching-greedy} 
    \begin{algorithmic} 
    
    \Input Arriving bus $a \in \mathcal{A}$, scheduled departures $\mathcal{D}$. 
    
    \State Let $d_\infty$ be a dummy departure with $t_{d_\infty} = \infty$. 
    
    \State Let $d \in \mathcal{D}$ be the unassigned departure with minimum $t_d$ satisfying:
    \State \quad \textbullet~Time feasibility: $t_d > t_a$.
    \State \quad \textbullet~Attribute match: $f_d = f_a$ and $s_d = s_a$.
    \State \quad \textbullet~Energy requirement: $e_d \le \sigma(t_a, t_d, e_a, \lambda)$.
    
    \If{such a $d$ exists}
        \State Mark $d$ as assigned.
        \State \Return Matched pair $(a, d)$.
    \Else
        \State \Return Matched pair $(a, d_\infty)$. 
        \State \Comment{Arrival is unmatched, but must park.}
    \EndIf
    \end{algorithmic} 
\end{algorithm}
\begin{algorithm}[h!]
    \caption{Batch Matcher.} \label{alg:matching-batched} 
    \begin{algorithmic}
    \Input Arriving bus $a \in \mathcal{A}$, scheduled departures $\mathcal{D}$, batch size $b$.
    
    \State Let $d_\infty$ be a dummy departure with $t_{d_\infty} = \infty$. 
    
    \State Let $B \subseteq \mathcal{D}$ be the batch of the next $b$ unassigned departures with the earliest departure times $t_d$, such that each $d \in B$ satisfies:
    \State \quad \textbullet~Time feasibility: $t_d > t_a$.
    \State \quad \textbullet~Attribute match: $f_d = f_a$ and $s_d = s_a$.
    \State \quad \textbullet~Energy requirement: $e_d \le \sigma(t_a, t_d, e_a, \lambda)$.
    
    \State $\delta_{min} \gets \infty$
    \State $d_{min} \gets \textit{null}$
        
    \ForEach{$d \in B$}
        \If{$f_a$ is \textit{electric}}
            \State $\delta \gets \sigma(t_a, t_d, e_a, \lambda) - e_d$ 
            \State \Comment{Minimise energy surplus.}
        \ElsIf{$f_a$ is \textit{diesel}}
            \State $\delta \gets t_d$ \Comment{Minimise departure time.}
        \EndIf    
    
        \If{$\delta < \delta_{min}$}
            \State $\delta_{min} \gets \delta$
            \State $d_{min} \gets d$
        \EndIf
    \EndFor \smallskip
    
    \If{$d_{min} \ne \textit{null}$}
        \State Mark $d_{min}$ as assigned.
        \State \Return Matched pair $(a, d_{min})$.    
    \Else
        \State \Return Matched pair $(a, d_\infty)$.
    \EndIf
    \end{algorithmic} 
\end{algorithm}

\subsubsection{Parking Heuristics} \label{sec:parkers}
Parking Heuristics determine the assignment of matched arrival-departure pairs to parking spaces in the depot. After being paired with a scheduled departure (or a dummy) by a Matching Heuristic, the arriving bus is assigned a lane to park in until its scheduled exit. 

The \textit{Fifo Parker} (Algorithm \ref{alg:parking-fifo}) assigns pairs to lanes following assignment rules adapted from Winter \citeyearpar{winter2000online}. 
The objective is to minimise the ``departure gap'' between consecutive buses in a lane, such that departures with similar departure times can be grouped together and empty lanes are kept for future flexibility.

When a matched pair $(a, d)$ is processed, the heuristic prioritises open lanes over empty lanes. 
A lane is considered feasible if the fuel type matches and its current rearmost bus $d_{rear}$ leaves before $d$. 
Among all feasible open lanes, the algorithm selects the one with maximum departure time of the rearmost bus $t_{d_{rear}}$ and where the time difference $t_d - t_{d_{rear}}$ is minimised. 
If this gap exceeds a threshold $\tau$, the algorithm prefers an empty lane. 
If multiple empty lanes matching the fuel type are available, any one of them can be chosen.

In the case that no physical space exists for a specific departure match, the match is broken, and the arrival $a$ is paired with a dummy. The parking process is then retried. 
If the bus still cannot be parked, the depot is considered physically full for that fuel type, and the parking attempt fails.
\begin{algorithm}[h]
    \caption{Fifo Parker.} \label{alg:parking-fifo} 
    \begin{algorithmic}
    
    \Input Matched pair $(a, d)$, lanes $\mathcal{Q}$, time threshold $\tau$. 
    
    \State Let $d_\infty$ be a dummy departure with $t_{d_\infty} = \infty$. 
    
    \State Let $q_{open}$ be the open lane of fuel type $f_a$, with departure $d_{rear}$ in the rearmost position, such that:
    \State \quad \textbullet~$t_{d_{rear}}$ is maximised and
    \State \quad \textbullet~$t_{d_{rear}}$ is non-blocking ($t_{d_{rear}} < t_d$). 
    
    \State Let $q_{empty}$ be an empty lane of fuel type $f_a$.
    
    \If{$q_{open}$ exists \textbf{and} ($t_d - t_{d_{rear}} \le \tau$ \textbf{or} $q_{empty}$ does not exist)}
        \State Assign $(a, d)$ to $q_{open}$.
        \State \Return \textbf{Parking Successful}
    \ElsIf{$q_{empty}$ exists}
        \State Assign $(a, d)$ to $q_{empty}$.
        \State \Return \textbf{Parking Successful}
    \Else \Comment{No feasible lane for matched departure $d$.}
        \If{$d \ne d_\infty$}
            \State Mark $d$ as unassigned. \Comment{Break match.}
            \State Match pair $(a, d_\infty)$. \Comment{Retry parking with dummy.}
        \Else
            \State \Return \textbf{Parking Unsuccessful} 
            \State \Comment{No depot capacity for this fuel type.}
        \EndIf
    \EndIf
    \end{algorithmic} 
\end{algorithm}

To maximise vehicle density within the lanes, the \textit{Quick-Fill Parker} (Algorithm \ref{alg:parking-quickfill}) uses a spatial optimisation strategy. 
While Fifo Parker prioritises temporal proximity to avoid large gaps in departure times, the Quick-Fill Parker focuses on filling up nearly-full lanes as quickly as possible.

When processing a matched pair $(a,d)$, the algorithm identifies all open lanes that satisfy the fuel type and FIFO constraints ($t_{d_{rear}} < t_d$). 
From these feasible candidates, it selects the one that currently has the least available lane capacity $\kappa_q$. 
By filling up nearly full lanes first, a larger number of empty lanes remain available for as long as possible. 
If no open lane is available, any one of the empty lanes with a matching fuel type is chosen.
In the case that no feasible open or empty lane exists, the same match-breaking recovery logic used in the Fifo Parker is applied. 
The arrival is assigned to a dummy instead, and the parking process is reattempted.
\begin{algorithm}[h]
    \caption{Quick-Fill Parker.} \label{alg:parking-quickfill} 
    \begin{algorithmic}
    
    \Input Matched pair $(a, d)$, lanes $\mathcal{Q}$.
    
    \State Let $d_\infty$ be a dummy departure with $t_{d_\infty} = \infty$. 
    
    \State Let $q_{open}$ be the open lane of fuel type $f_a$, with departure $d_{rear}$ in the rearmost position, such that:
    \State \quad \textbullet~$\kappa_{q_{open}}$ is minimised and
    \State \quad \textbullet~$t_{d_{rear}}$ is non-blocking ($t_{d_{rear}} < t_d$). 
    
    \State Let $q_{empty}$ be an empty lane of fuel type $f_a$.
    
    \If{$q_{open}$ exists}
        \State Assign $(a, d)$ to $q_{open}$.
        \State \Return \textbf{Parking Successful}
    \ElsIf{$q_{empty}$ exists}
        \State Assign $(a, d)$ to $q_{empty}$.
        \State \Return \textbf{Parking Successful}
    \Else \Comment{No feasible lane for matched departure $d$.}
        \If{$d \ne d_\infty$}
            \State Mark $d$ as unassigned.
            \State Match pair $(a, d_\infty)$. \Comment{Retry parking with dummy.}
        \Else
            \State \Return \textbf{Parking Unsuccessful}
        \EndIf
    \EndIf
    \end{algorithmic} 
\end{algorithm}


\subsection{Full Heuristics}
\label{sec:full_heuristics}
Full Heuristics do not separate the matching from the parking process, but instead combine them into a single decision process for the incoming arrivals.

Following the approach from Winter \citeyearpar{winter2000online}, the \textit{Best-Fit Heuristic} (Algorithm \ref{alg:full-bestfit}) simultaneously evaluates potential departure matches and parking positions.
For each arriving bus, the heuristic searches the entire set of open lanes and available departures (including the dummy departure for cases where no scheduled trip is feasible) to identify the pairing ($q_{open}, d_{open}$) that minimises the time gap between the new trip and the bus currently parked at the rear of an open lane ($t_{d_{open}} - t_{d_{rear}}$). 
In other words, the algorithm minimises the difference in departure time between any unassigned departure and the current rearmost departure in any open lane, while satisfying FIFO and attribute constraints. 
Similar to the Fifo Parker, the algorithm resorts to any matching empty lane if no open lanes are feasible or the departure gap exceeds a threshold $\tau$.
\begin{algorithm}[h]
    \caption{Best-Fit Heuristic.} \label{alg:full-bestfit}
    \begin{algorithmic}
    
    \Input Arriving bus $a \in \mathcal{A}$, scheduled departures $\mathcal{D}$, lanes $\mathcal{Q}$, time threshold $\tau$.
    
    \State Let $d_\infty$ be a dummy departure with $t_{d_\infty} = \infty$.
    
    \State Let $\mathcal{D}_{feas} \subseteq \mathcal{D} \cup \{d_\infty\}$ be the subset of feasible departures for arrival $a$, such that each $d \in \mathcal{D}_{feas}$ satisfies:
    \State \quad \textbullet~Time feasibility: $t_d > t_a$.
    \State \quad \textbullet~Attribute match: $f_d = f_a$ and $s_d = s_a$.
    \State \quad \textbullet~Energy requirement: $e_d \le \sigma(t_a, t_d, e_a, \lambda)$.
    
    \State Let $(q_{open}, d_{open}) \in \mathcal{Q} \times \mathcal{D}_{feas}$ be the pair of unassigned departure and open lane of type $f_a$, with departure $d_{rear}$ in the rearmost position, such that:
    \State \quad \textbullet~$t_{d_{open}} - t_{d_{rear}}$ is minimised and 
    \State \quad \textbullet~$t_{d_{rear}}$ is non-blocking ($t_{d_{rear}} < t_d$). 
    
    \State Let $(q_{empty}, d_{empty}) \in \mathcal{Q} \times \mathcal{D}_{feas}$ be a pair of empty lane of type $f_a$ and unassigned departure, such that $t_{d_{empty}}$ is minimised.
    
    \If{$q_{open}$ exists \textbf{and} ($t_{d_{open}} - t_{d_{rear}} \le \tau$ \textbf{or} $q_{empty}$ does not exist)}
        \State Mark $d_{open}$ as assigned.
        \State Assign $(a, d_{open})$ to $q_{open}$.
        \State \Return \textbf{Parking Successful}
    \ElsIf{$q_{empty}$}
        \State Mark $d_{empty}$ as assigned.
        \State Assign $(a, d_{empty})$ to $q_{empty}$.
        \State \Return \textbf{Success}
    \Else
         \State \Return \textbf{Parking Unsuccessful} 
         \State \Comment{No depot capacity for this fuel type.}
    \EndIf
    \end{algorithmic}
\end{algorithm}
 
The \textit{Blind-Parking Heuristic} (Algorithm \ref{alg:full-blind}) follows a reactive, event-driven approach that decouples the parking decision from the matching process entirely. 
It handles two types of events: the arrival of a bus $a \in \mathcal{A}$ and the scheduled departure of a bus $d \in \mathcal{D}$. 
When a bus arrives at the depot, the algorithm assigns it to a lane. 
Conversely, when a vehicle is required for a scheduled departure, the heuristic selects an eligible parked bus from the lanes to perform the trip.

Arriving buses are parked greedily based on the least available lane capacity $\kappa_q$, with no regard for their eventual departure times. 
The algorithm prioritises open lanes $q_{match}$ that already contain buses of the same size and fuel type, effectively grouping identical bus types into contiguous blocks.
If none are available, it searches for any empty lane of matching fuel type.
In the case that neither is available, it resorts to open lanes $q_{other}$ with a matching fuel type. 
This phase is ``blind'' because it ignores the eventual departure times of the buses.

When a departure is scheduled, the algorithm searches for a suitable bus. 
It scans the frontmost positions of the lanes to find an unassigned bus with matching size, fuel type and energy requirement. 
Among multiple candidates, the algorithm selects the bus that has been in the depot the longest (minimum $t_a$).
\begin{algorithm}[h]
    \caption{Blind Heuristic.}
    \label{alg:full-blind}
    \begin{algorithmic}
    
    \Input Arrival $a \in \mathcal{A}$ or departure $d \in \mathcal{D}$, lanes $\mathcal{Q}$.
    
    \If{$a \in \mathcal{A}$}
        \State Let $q_{match}$ be the open lane of fuel type $f_a$, with bus $a_{match}$ of size $s_a$ in the rearmost position, such that $\kappa_{q_{match}}$ is minimised.
        \State Let $q_{other}$ be the open lane of fuel type $f_a$, such that $\kappa_{q_{other}}$ is minimised.
        \State Let $q_{empty}$ be an empty lane of fuel type $f_a$.
        
        \If{$q_{match}$ exists}
            \State Assign $a$ to $q_{match}$.
            \State \Return \textbf{Parking Successful}
        \ElsIf{$q_{empty}$ exists}
            \State Assign $a$ to $q_{empty}$.
            \State \Return \textbf{Parking Successful}
        \ElsIf{$q_{other}$ exists}
            \State Assign $a$ to $q_{other}$.
            \State \Return \textbf{Parking Successful}
        \Else
            \State \Return \textbf{Parking Unsuccessful} 
            \State \Comment{No depot capacity for this fuel type.}
        \EndIf
    \EndIf
    
    \If{$d \in \mathcal{D}$}
        \State Let $a$ be the frontmost unassigned arrival of a lane with minimum $t_a$ satisfying:
        \State \quad \textbullet~Attribute match: $f_a = f_d$ and $s_a = s_d$.
        \State \quad \textbullet~Energy requirement: $\sigma(t_a, t_d, e_a, \lambda) \ge e_d$.
        
        \If{$a$ exists}
            \State Mark $d$ as assigned.
            \State \Return Matched pair $(a, d)$.
        \Else
            \State Mark $d$ as unassigned.
            \State \Return \textbf{Assignment Unsuccessful} 
            \State \Comment{No bus for this departure type.}
        \EndIf
    \EndIf
    \end{algorithmic}
\end{algorithm}

\newpage
\section{Experimental Evaluation} \label{chap:results}

We now evaluate the performance of the algorithms' performance using real-world operational data and identify the factors behind any operational failures.
We begin by detailing the experimental setup and necessary data processing.
Next, we assess heuristic performance through a comparison with optimal solutions.
Finally, we investigate the root causes of any remaining failures by testing the limits of depot capacity and charging infrastructure to determine the actual boundaries of feasible parking and dispatching.

\subsection{Dataset and Experimental Setup} \label{sec:test_data}
We evaluate our approach using real-world data from a German public transport company. 
Although the data reflect real vehicle movements in and out of the bus depot, we must make several adjustments and assumptions to reconstruct missing technical parameters and establish a realistic operational setting that fits our model. 
These assumptions are established in consultation with our industry partner and aim to balance a realistic representation of depot operations with the practical simplifications needed for a feasible implementation.

\begin{figure*}[h]
    \centering
    \includegraphics[width=0.8\linewidth]{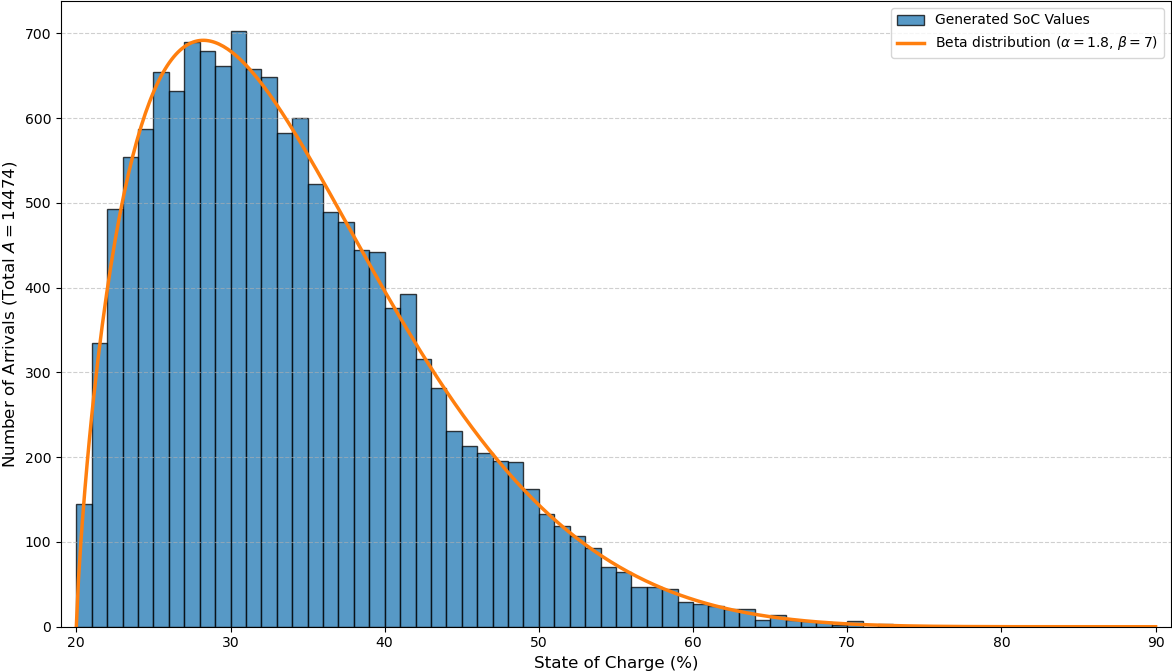}
    \caption{Beta distribution and generated SoC values across all instances.}
    \label{fig:SoC_dist}
\end{figure*}

The available data does not include information regarding the state-of-charge (SoC) of arriving electric buses or the specific energy requirements of scheduled trips.
We choose the initial SoC values for electric buses by drawing from a beta distribution with shape parameters $\alpha = 1.8$ and $\beta = 7$, scaled to a range between $20\%$ and $90\%$, as illustrated in Figure \ref{fig:SoC_dist}.
We set the charging rate at $\lambda = 0.3\%$ per minute, which corresponds to $18\%$ per hour. This rate allows most vehicles to reach a full charge within $3$ to $4$ hours.
Diesel buses are assigned an initial energy level of $100\%$. 
For departures, we assume a consistent energy requirement of $100\%$ across all scheduled trips. 

Another challenge is that the data only contains the entry and exit times for vehicles, providing no information about the buses already parked in the depot at the beginning of an operational day. 
To resolve this and simulate a continuous operation, we incorporate arrivals from the previous day into each single-day instance. 
This allows us to track which buses have entered the depot prior to the target date and handle them with the same assignment and parking logic as subsequent arrivals.
To account for the fact that fewer departures occur during the weekend (Saturday and Sunday) than during the regular working week (Monday to Friday), we incorporate arrivals from the previous two days if the considered instance is a Monday.
Similarly, for four-day instances, Monday is used to track incoming vehicles and populate the depot, while the primary evaluation of arrivals and departures covers the remainder of the work week from Tuesday to Friday.

In total, we select $27$ single-day instances and $9$ four-day instances from a real-life dataset provided by a German public transport company, covering the period between April 2025 and December 2025.
This includes three single-day and one four-day instance per month to capture seasonal variations in the schedule, such as local school holidays (often operating on a reduced schedule in Germany) and unique operational events like the change from summer to winter time in October or the working day following a public holiday in June, as seen in Table \ref{tab:instances}.
\begin{table}[b!]
    \centering
    \small
    \setlength{\tabcolsep}{2pt}
    \begin{tabular}{@{} l ll ll ll ll @{}}
    \toprule
    \textbf{Month} & \multicolumn{2}{c}{\textbf{Instance 1}} & \multicolumn{2}{c}{\textbf{Instance 2}} & \multicolumn{2}{c}{\textbf{Instance 3}} & \multicolumn{2}{c}{\textbf{Instance 4}} \\
    \cmidrule(r){2-3} \cmidrule(r){4-5} \cmidrule(r){6-7} \cmidrule(){8-9}
    & Date & Day & Date & Day & Date & Day & \multicolumn{2}{c}{Dates (5-day)} \\
    \midrule
    Apr & 10.04.$^\dagger$ & Thu & 25.04. & Fri & 30.04. & Wed & 14.04.--18.04.$^\dagger$ \\
    May & 12.05. & Mon & 23.05. & Fri & 28.05. & Wed & 05.05.--09.05. \\
    Jun & 07.06. & Sat & 10.06.$^\ddagger$ & Tue & 18.06. & Wed & 23.06.--27.06. \\
    Jul & 04.07. & Fri & 15.07.$^\dagger$ & Tue & 31.07.$^\dagger$ & Thu & 21.07.--25.07.$^\dagger$ \\
    Aug & 06.08.$^\dagger$ & Wed & 21.08. & Thu & 25.08. & Mon & 11.08.--15.08.$^\dagger$ \\
    Sep & 11.09. & Thu & 23.09. & Tue & 28.09. & Sun & 01.09.--05.09. \\
    Oct & 01.10. & Wed & 26.10.$^\ddagger$ & Sun & 28.10. & Tue & 20.10.--24.10. \\
    Nov & 07.11. & Fri & 11.11. & Tue & 29.11. & Sat & 17.11.--21.11. \\
    Dec & 05.12. & Fri & 11.12. & Thu & 15.12. & Mon & 15.12.--19.12. \\ 
    \bottomrule
    \end{tabular}
    \caption{Selected evaluation instances. Symbols indicate local school holidays ($\dagger$) and unique operational events ($\ddagger$).}
    \label{tab:instances}
\end{table}
The selection maintains a balanced distribution of weekdays and weekends, though we prioritise Tuesday through Friday as these days represent the highest operational demand.

To prepare the raw data for our evaluation, we first carry out several anonymisation and pre-processing steps. 
This involves mapping company-specific vehicle and lane types to our standardised categories, as well as filtering the arrival data to remove duplicate incoming vehicles from the previous day. Table \ref{tab:bus_types} shows the distribution of bus types in our selected instances.
\begin{table}[h]
    \centering
    \small
    \begin{tabular}{@{} r ll ll @{}}
    \toprule
    & \multicolumn{2}{c}{\textbf{Arrivals}} & \multicolumn{2}{c}{\textbf{Departures}} \\
    \cmidrule(r){2-3} \cmidrule(){4-5}
    \textbf{Vehicle Type} & {Total} & {Avg/Day} & {Total} & {Avg/Day} \\ 
    \midrule
    \multicolumn{5}{l}{\textit{Single-day instances (27 days overall)}} \\ 
    \addlinespace[2pt]
    Electric Small  & 279   & 10.33  & 150   & 5.56   \\
    Electric Large  & 6659  & 246.63 & 4553  & 168.63 \\
    Diesel Small   & 84    & 3.11   & 49    & 1.81   \\
    Diesel Large    & 5360  & 198.52 & 3366  & 124.67 \\ 
    \cmidrule(lr){1-5}
    \textbf{Total} & \textbf{12382} & \textbf{458.59} & \textbf{8118} & \textbf{300.67} \\
    \midrule[1pt]
    \addlinespace[4pt]
    \multicolumn{5}{l}{\textit{Four-day instances (45 days overall)}} \\ 
    \addlinespace[2pt]
    Electric Small  & 238   & 5.29   & 192   & 5.33   \\
    Electric Large  & 7298  & 162.18 & 6494  & 180.39 \\
    Diesel Small    & 61    & 1.36   & 49    & 1.36   \\
    Diesel Large    & 5163  & 114.73 & 4476  & 124.33 \\
    \cmidrule(lr){1-5}
    \textbf{Total} & \textbf{12760} & \textbf{283.56} & \textbf{11211} & \textbf{311.42} \\
    \bottomrule
    \end{tabular}
    \caption{Bus type distribution for single-day and four-day instances: totals and daily averages.}
    \label{tab:bus_types}
\end{table}

Next, we add the randomly generated SoC values to the arrivals and the ER value for all departures.
To ensure data privacy, we hash all sensitive identifiers, including vehicle and disposition IDs and numbers.
Finally, to ensure consistency with our model, we add one-second offsets to any duplicate timestamps in order to create a distinct chronological sequence for the arrival and departure events.

The depot layout remains fixed across all instances and comprises 230 parking positions.
Of those, 120 are equipped with electric chargers, and 110 are reserved for diesel buses.
These parking positions are distributed across 42 lanes, each containing between 3 and 10 parking spots, as detailed in Table \ref{tab:lane_types}.
\begin{table}[b!]
    \centering
    \begin{tabular}
    {@{} r @{\hspace{1.5em}} rr @{}}
    \toprule
    & \multicolumn{2}{c}{\textbf{Lane Count}} \\
    \cmidrule(){2-3}
    \textbf{Capacity} (Spots/Lane) & {Diesel} & {Electric} \\ 
    \midrule
    3  & 18    & --  \\
    4  & --  & 6     \\
    6  & 1     & --  \\
    8  & --  & 12    \\
    10 & 5     & --  \\ 
    \midrule
    \textbf{Total Spots} & \textbf{110} & \textbf{120} \\ 
    \textbf{Total Lanes} & \textbf{24}  & \textbf{18}  \\
    \bottomrule
    \end{tabular}
    \caption{Overview of lane specifications and depot capacity.}
    \label{tab:lane_types}
\end{table}

We implement the \textsc{EBDPLIN} model using Gurobi Optimizer $13.0$ on Linux.
All computational experiments are performed on an Intel Xeon Silver $4314$ CPU ($2.40$ GHz) with $256$ GB of RAM.
The evaluation covers the two Full Heuristics and four Composed Heuristics with all combinations of Matchers and Parkers.
In terms of additional parameters, in single-day instances, we set a batch size of $b = 10$ for the Batch Matcher and use thresholds of $\tau = \infty$ and $\tau = 1$ for Fifo Parker and BestFit, respectively.
For four-day instances, the Fifo Parker threshold is adjusted to $\tau = 60$.

\subsection{Heuristic Performance} \label{sec:heur_performance}
We now present computational results of the \textsc{EBDPLIN} model and the proposed heuristic framework. 
First, we benchmark the heuristics against exact solutions and lower bounds to establish their reliability.
Next, we investigate the underlying cause of the remaining failures by testing various operational adjustments, specifically varying charging parameters and increasing depot capacity, to determine which factors truly limit depot performance.
Results for single-day and four-day instances are presented separately.

Table \ref{tab:result_ilp} summarises the instance sizes, model dimensions, and resulting failures for the best performing heuristic, the ILP, and the lower bound obtained from the LP relaxation on the single-day instances.
A notable trend in the results is that Monday instances (along with June 10, which followed a public holiday) exhibit a significantly higher volume of failures compared to other weekdays in single-day instances.
This can be primarily attributed to the reduced arrival frequency on weekends and public holidays, which results in an insufficient vehicle inventory to meet the high departure demand typical of a Monday morning.
While those low-volume instances on Mondays and weekends are solved to optimality within one hour, the high-volume weekdays reveal a distinct limit for computational feasibility.
Once the input size exceeds approximately $540$ arrivals, the ILP consistently reaches the $24$-hour time limit without converging.
However, instance size is not the only limiting factor.
Even school holiday instances with fewer than $380$ arrivals remain unsolved, suggesting that the underlying structure and density of the data are just as critical as the number of vehicles.
This complexity is likely exacerbated by the high degree of symmetry in the problem.
With hundreds of identical buses and interchangeable lane positions, the solver wastes significant computational effort exploring solutions that are mathematically distinct but practically identical.
In contrast, the heuristics successfully match the lower bound failure counts in all $27$ instances, achieving optimal outcomes in less than one second, even in cases where the exact model reaches its computational limits.
\begin{table*}[ht!]
\centering
\setlength{\tabcolsep}{3pt}
\newcommand{\tmark}[1]{#1\rlap{*}}
\begin{tabular}
{@{} ll @{\hspace{1em}} rrr @{\hspace{1em}} rrr @{\hspace{1em}} rrr @{\hspace{1em}} r @{}}
\toprule
\multicolumn{2}{c}{Instance} & \multicolumn{3}{c}{Size} & \multicolumn{3}{c}{Dimensions ($10^3$)} & \multicolumn{3}{c}{Failures} & \multicolumn{1}{c}{Time} \\ 
\cmidrule(r){1-2} \cmidrule(r){3-5} \cmidrule(r){6-8} \cmidrule(r){9-11} \cmidrule(){12-12}
Date & Day & A & D & P & Rows & Cols & Nonz. & LB & ILP & H & min \\ 
\midrule
10.04. & Thu$^\dagger$ & 379 & 247 & 230 & 3373 & 101 & 59762 & 0 & \tmark{1} & 0 & $>1440$ \\
25.04. & Fri & 539 & 348 & 230 & 5260 & 147 & 96397 & 0 & \tmark{10} & 0 & $>1440$ \\
30.04. & Wed & 540 & 349 & 230 & 5260 & 147 & 96832 & 0 & \tmark{9} & 0 & $>1440$ \\
\addlinespace[0.3em]
12.05. & Mon & 431 & 349 & 230 & 3321 & 117 & 72342 & 96 & 96 & 96 & 53 \\
23.05. & Fri & 545 & 353 & 230 & 5359 & 149 & 98703 & 0 & \tmark{8} & 0 & $>1440$ \\
28.05. & Wed & 545 & 350 & 230 & 5224 & 147 & 96832 & 7 & \tmark{9} & 7 & $>1440$ \\
\addlinespace[0.3em]
07.06. & Sat & 328 & 134 & 230 & 1834 & 687 & 27954 & 0 & 0 & 0 & 13 \\
10.06. & Tue & 392 & 349 & 230 & 2642 & 107 & 65354 & 135 & 135 & 135 & 31 \\
18.06. & Wed & 540 & 349 & 230 & 5308 & 147 & 96976 & 2 & \tmark{8} & 2 & $>1440$ \\
\addlinespace[0.3em]
04.07. & Fri & 539 & 348 & 230 & 5300 & 147 & 96520 & 2 & \tmark{8} & 2 & $>1440$ \\
15.07. & Tue$^\dagger$ & 379 & 247 & 230 & 3303 & 100 & 59551 & 0 & \tmark{2} & 0 & $>1440$ \\
31.07. & Thu$^\dagger$ & 378 & 247 & 230 & 3358 & 100 & 59519 & 0 & \tmark{1} & 0 & $>1440$ \\
\addlinespace[0.3em]
06.08. & Wed$^\dagger$ & 378 & 247 & 230 & 3338 & 100 & 59459 & 0 & \tmark{1} & 0 & $>1440$ \\
21.08. & Thu & 540 & 349 & 230 & 5266 & 147 & 96850 & 0 & \tmark{21} & 0 & $>1440$ \\
25.08. & Mon & 431 & 349 & 230 & 3317 & 117 & 72331 & 97 & 97 & 97 & 60 \\
\addlinespace[0.3em]
11.09. & Thu & 540 & 349 & 230 & 5294 & 147 & 96933 & 1 & \tmark{7} & 1 & $>1440$ \\
23.09. & Tue & 540 & 349 & 230 & 5296 & 147 & 96940 & 1 & \tmark{12} & 1 & $>1440$ \\
28.09. & Sun & 192 & 115 & 230 & 849 & 42 & 13879 & 2 & 2 & 2 & 9 \\
\addlinespace[0.3em]
01.10. & Wed & 548 & 349 & 230 & 5413 & 149 & 98485 & 0 & \tmark{4} & 0 & $>1440$ \\
26.10. & Sun & 207 & 115 & 230 & 954 & 45 & 15216 & 0 & 0 & 0 & 9 \\
28.10. & Tue & 541 & 349 & 230 & 5297 & 147 & 97092 & 0 & \tmark{10} & 0 & $>1440$ \\
\addlinespace[0.3em]
07.11. & Fri & 543 & 348 & 230 & 5356 & 148 & 97477 & 1 & \tmark{5} & 1 & $>1440$ \\
11.11. & Tue & 541 & 349 & 230 & 5302 & 147 & 97173 & 0 & \tmark{9} & 0 & $>1440$ \\
29.11. & Sat & 327 & 134 & 230 & 1836 & 68 & 27839 & 0 & 0 & 0 & 8 \\
\addlinespace[0.3em]
05.12. & Fri & 539 & 348 & 230 & 5292 & 147 & 96495 & 1 & \tmark{3} & 1 & $>1440$ \\
11.12. & Thu & 549 & 349 & 230 & 5456 & 149 & 98772 & 1 & \tmark{9} & 1 & $>1440$ \\
15.12. & Mon & 431 & 349 & 230 & 3323 & 118 & 72296 & 98 & 98 & 98 & 68 \\
\bottomrule
\end{tabular}
\caption{Comparison of failure counts for the lower bound (LB), ILP, and best performing heuristic (H) across single-day instances. 
$A$, $D$, and $P$ represent the number of arrivals, departures, and parking positions.
``Nonz.'' and ``Time'' denote the number of nonzeros and the computation time for the ILP, respectively.
Symbols indicate ILP instances reaching the $1440$-minute time limit ($^*$) and school holidays ($\dagger$).}
\label{tab:result_ilp}
\end{table*}

\begin{figure*}[p]
    \centering
    \includegraphics[width=\linewidth]{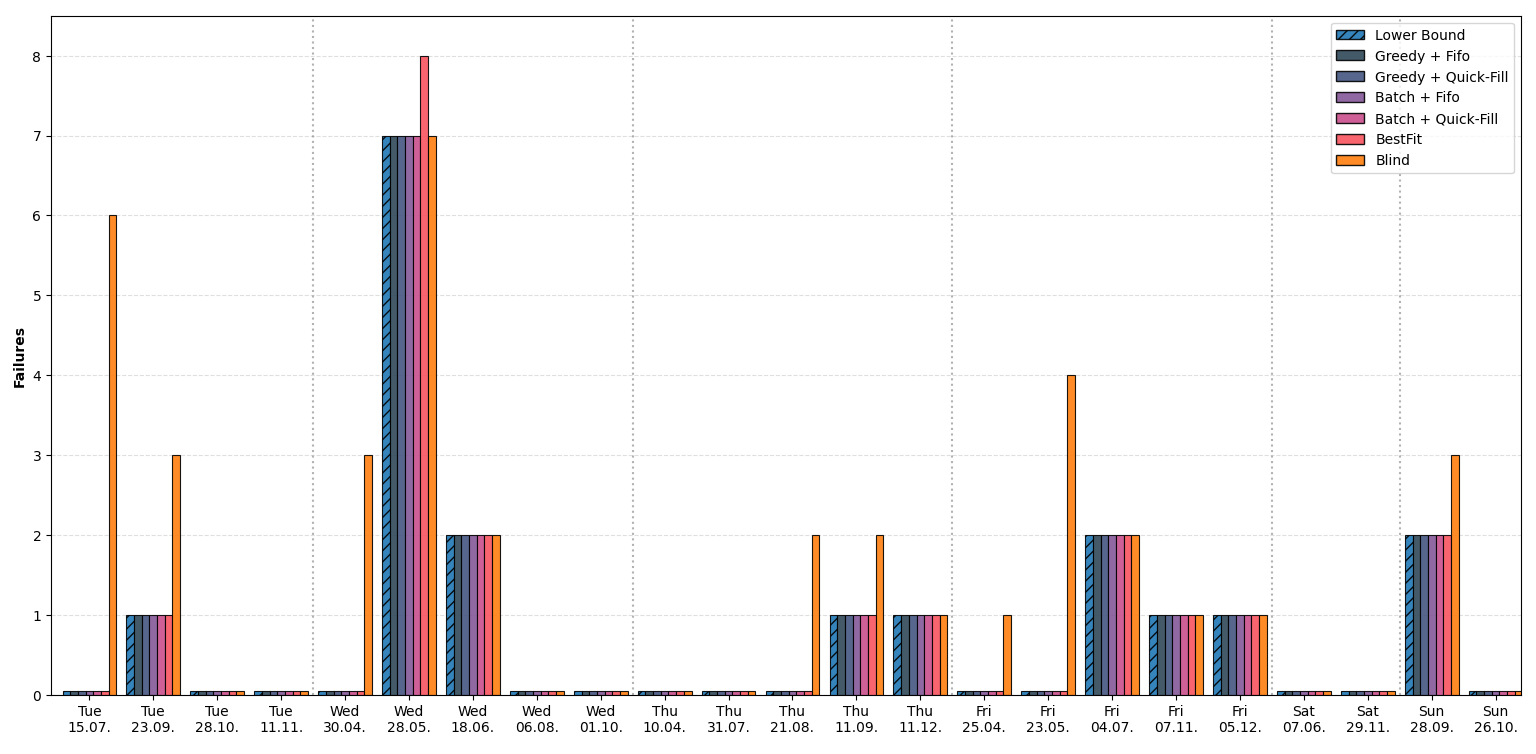}
    \caption{Comparison of failure counts for each heuristic and lower bound across single-day instances (without Mondays).}
     \label{fig:result_heur_1day}
\end{figure*}

\begin{figure*}[p]
    \centering
    \includegraphics[width=\linewidth]{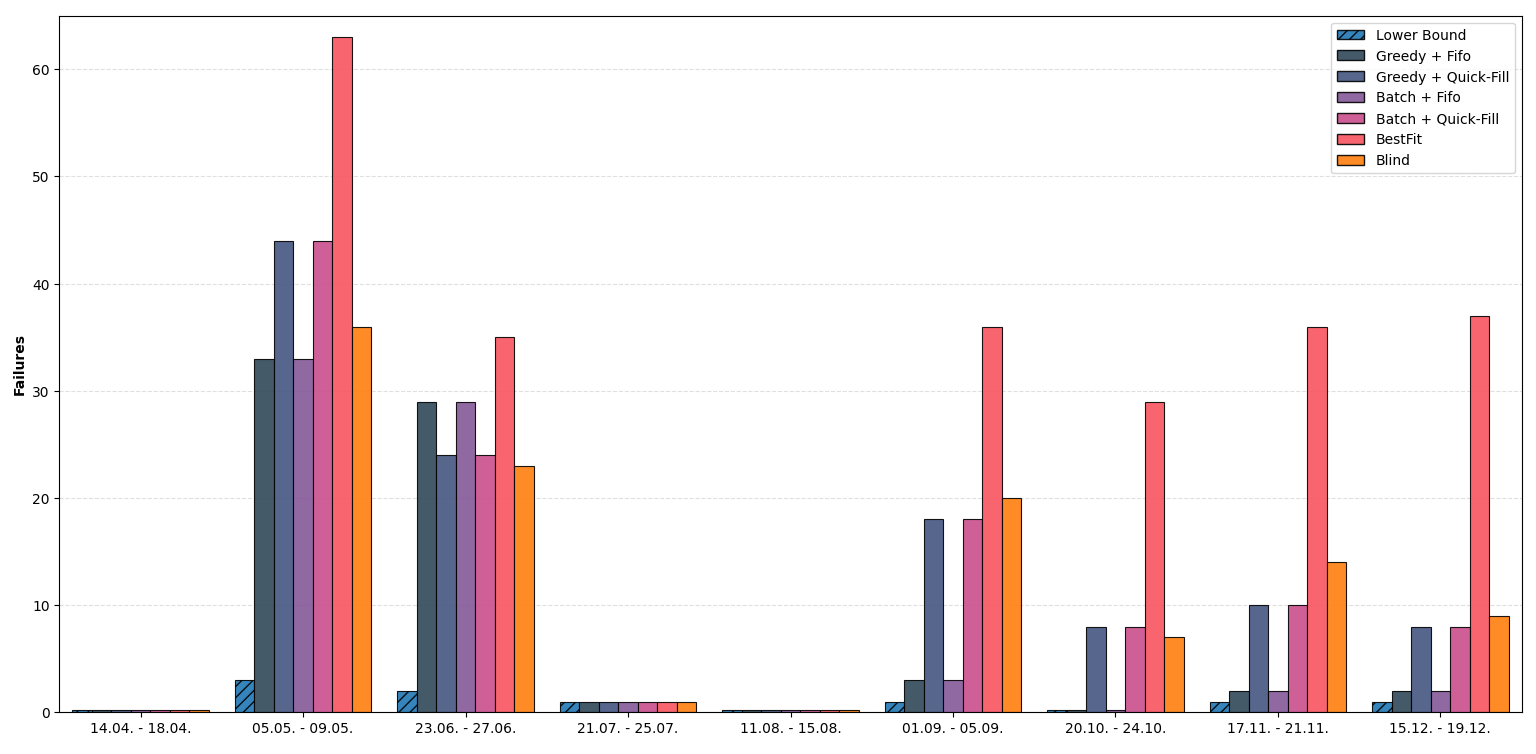}
    \caption{Comparison of failure counts for each heuristic and lower bound across four-day instances.}
    \label{fig:result_heur_5day}
\end{figure*}

Table \ref{tab:result_heur_1day} and Figure \ref{fig:result_heur_1day} provide a detailed breakdown for each heuristic configuration across the single-day instances. 
The Composed Heuristics are categorised by their Matcher-Parker combinations: $C_1$ (Greedy + Fifo), $C_2$ (Greedy + Quick-Fill), $C_3$ (Batch + Fifo), and $C_4$ (Batch + Quick-Fill).
The results demonstrate that the majority of the proposed algorithms are highly effective on the single-day instances.
Each configuration of the Composed Heuristics ($C_1-C_4$) matches the lower bound in all $27$ test cases, while the BestFit Heuristic ($F_1$) proves nearly as robust, diverging by only one failure in one instance.
A more pronounced performance gap occurs with the Blind Heuristic ($F_2$), which matches the lower bound in only approximately $60\%$ of cases, deviating by up to six failures.
The large number of variables and constraints prevents us from computing exact integer solutions for four-day instances. 
Consequently, our evaluation of these instances is limited to the comparison of heuristic performance against the lower bound of the LP relaxation, as summarised in Table \ref{tab:result_heur_5day} and Figure \ref{fig:result_heur_5day}, without knowledge of the specific distance between this bound and the optimal integer result.
The results demonstrate that heuristic performance on four-day instances is less consistent than on single-day instances, varying significantly depending on the schedule density.
During school holiday periods (April, July, and August), when demand is lower, all heuristics consistently match the lower bound and achieve optimal solutions.
For high-volume instances, however, a clear performance gap emerges.
In May and June, even the best-performing heuristics exceed the lower bound by $30$ and $20$ failures, respectively (averaging $5$-$7.5$ failures per day).
Notably, on the remaining instances, the Composed Heuristics using the Fifo Parker ($C_1, C_3$) clearly outperform the other heuristics, diverging from the lower bound by only one to two failures.
In contrast to the single-day instances, the Blind Heuristic ($F_2$) proves more robust than BestFit ($F_1$) over a full week, with an average deviation from the lower bound of $17$ compared to $28$ failures.
\begin{table*}[p]
    \centering
    \setlength{\tabcolsep}{3pt}
    \begin{tabular}
    {@{} ll @{\hspace{1em}} rrr @{\hspace{1em}} rrrrrr @{\hspace{1em}} r @{}}
    \toprule
    \multicolumn{2}{c}{Instance} & \multicolumn{3}{c}{Size} & \multicolumn{6}{c}{Heuristics} \\  
    \cmidrule(r){1-2} \cmidrule(r){3-5} \cmidrule(r){6-11}
    Date & Day & A & D & P & $C_1$ & $C_2$ & $C_3$ & $C_4$ & $F_1$ & $F_2$ & LB \\ 
    \midrule
    10.04. & Thu & 379 & 247 & 230 & 0 & 0 & 0 & 0 & 0 & 0 & 0 \\
    25.04. & Fri & 539 & 348 & 230 & 0 & 0 & 0 & 0 & 0 & 1 & 0 \\
    30.04. & Wed & 540 & 349 & 230 & 0 & 0 & 0 & 0 & 0 & 3 & 0 \\
    \addlinespace[0.3em]
    12.05. & Mon & 431 & 349 & 230 & 96 & 96 & 96 & 96 & 96 & 98 & 96 \\
    23.05. & Fri & 545 & 353 & 230 & 0 & 0 & 0 & 0 & 0 & 4 & 0 \\
    28.05. & Wed & 545 & 350 & 230 & 7 & 7 & 7 & 7 & 8 & 7 & 7 \\
    \addlinespace[0.3em]
    07.06. & Sat & 328 & 134 & 230 & 0 & 0 & 0 & 0 & 0 & 0 & 0 \\
    10.06. & Tue & 392 & 349 & 230 & 135 & 135 & 135 & 135 & 135 & 139 & 135 \\
    18.06. & Wed & 540 & 349 & 230 & 2 & 2 & 2 & 2 & 2 & 2 & 2 \\
    \addlinespace[0.3em]
    04.07. & Fri & 539 & 348 & 230 & 2 & 2 & 2 & 2 & 2 & 2 & 2 \\
    15.07. & Tue & 379 & 247 & 230 & 0 & 0 & 0 & 0 & 0 & 6 & 0 \\
    31.07. & Thu & 378 & 247 & 230 & 0 & 0 & 0 & 0 & 0 & 0 & 0 \\
    \addlinespace[0.3em]
    06.08. & Wed & 378 & 247 & 230 & 0 & 0 & 0 & 0 & 0 & 0 & 0 \\
    21.08. & Thu & 540 & 349 & 230 & 0 & 0 & 0 & 0 & 0 & 2 & 0 \\
    25.08. & Mon & 431 & 349 & 230 & 97 & 97 & 97 & 97 & 97 & 98 & 97 \\
    \addlinespace[0.3em]
    11.09. & Thu & 540 & 349 & 230 & 1 & 1 & 1 & 1 & 1 & 2 & 1 \\
    23.09. & Tue & 540 & 349 & 230 & 1 & 1 & 1 & 1 & 1 & 3 & 1 \\
    28.09. & Sun & 192 & 115 & 230 & 2 & 2 & 2 & 2 & 2 & 3 & 2 \\
    \addlinespace[0.3em]
    01.10. & Wed & 548 & 349 & 230 & 0 & 0 & 0 & 0 & 0 & 0 & 0 \\
    26.10. & Sun & 207 & 115 & 230 & 0 & 0 & 0 & 0 & 0 & 0 & 0 \\
    28.10. & Tue & 541 & 349 & 230 & 0 & 0 & 0 & 0 & 0 & 0 & 0 \\
    \addlinespace[0.3em]
    07.11. & Fri & 543 & 348 & 230 & 1 & 1 & 1 & 1 & 1 & 1 & 1 \\
    11.11. & Tue & 541 & 349 & 230 & 0 & 0 & 0 & 0 & 0 & 0 & 0 \\
    29.11. & Sat & 327 & 134 & 230 & 0 & 0 & 0 & 0 & 0 & 0 & 0 \\
    \addlinespace[0.3em]
    05.12. & Fri & 539 & 348 & 230 & 1 & 1 & 1 & 1 & 1 & 1 & 1 \\
    11.12. & Thu & 549 & 349 & 230 & 1 & 1 & 1 & 1 & 1 & 1 & 1 \\
    15.12. & Mon & 431 & 349 & 230 & 98 & 98 & 98 & 98 & 98 & 100 & 98 \\
    \bottomrule
    \end{tabular}
    \caption{Comparison of failure counts for each individual heuristic ($C_1-C_4, F_1, F_2$) and lower bound (LB) across single-day instances.
    $A$, $D$, and $P$ represent the number of arrivals, departures, and parking positions.}
    \label{tab:result_heur_1day}
\end{table*}
\begin{table*}[p]
    \centering
    \setlength{\tabcolsep}{3pt}
    \begin{tabular}
    {@{} c @{\hspace{1em}} rrr @{\hspace{1em}} rrrrrr @{\hspace{1em}} r @{}}
    \toprule
    & \multicolumn{3}{c}{Size} & \multicolumn{6}{c}{Heuristics} \\  
    \cmidrule(r){2-4} \cmidrule(r){5-10}
    Instance & A & D & P & $C_1$ & $C_2$ & $C_3$ & $C_4$ & $F_1$ & $F_2$ & LB \\ 
    \midrule
    14.04.--18.04. & 995 & 854 & 230 & 0 & 0 & 0 & 0 & 0 & 0 & 0 \\
    05.05.--09.05. & 1587 & 1396 & 230 & 33 & 44 & 33 & 44 & 63 & 36 & 3 \\
    23.06.--27.06. & 1591 & 1400 & 230 & 29 & 24 & 29 & 24 & 35 & 23 & 2 \\
    21.07.--25.07. & 1119 & 988 & 230 & 1 & 1 & 1 & 1 & 1 & 1 & 1 \\
    11.08.--15.08. & 1119 & 988 & 230 & 0 & 0 & 0 & 0 & 0 & 0 & 0 \\
    01.09.--05.09. & 1591 & 1400 & 230 & 3 & 18 & 3 & 18 & 36 & 20 & 1 \\
    20.10.--24.10. & 1586 & 1395 & 230 & 0 & 8 & 0 & 8 & 29 & 7 & 0 \\
    17.11.--21.11. & 1585 & 1395 & 230 & 2 & 10 & 2 & 10 & 36 & 14 & 1 \\
    15.12.--19.12. & 1587 & 1395 & 230 & 2 & 8 & 2 & 8 & 37 & 9 & 1 \\
    \bottomrule
    \end{tabular}
    \caption{Comparison of failure counts for each individual heuristic ($C_1-C_4, F_1, F_2$) and lower bound (LB) across four-day instances.
    $A$, $D$, and $P$ represent the number of arrivals, departures, and parking positions.}
    \label{tab:result_heur_5day}
\end{table*}

\begin{figure*}[h!]
    \centering
    \includegraphics[width=0.85\linewidth]{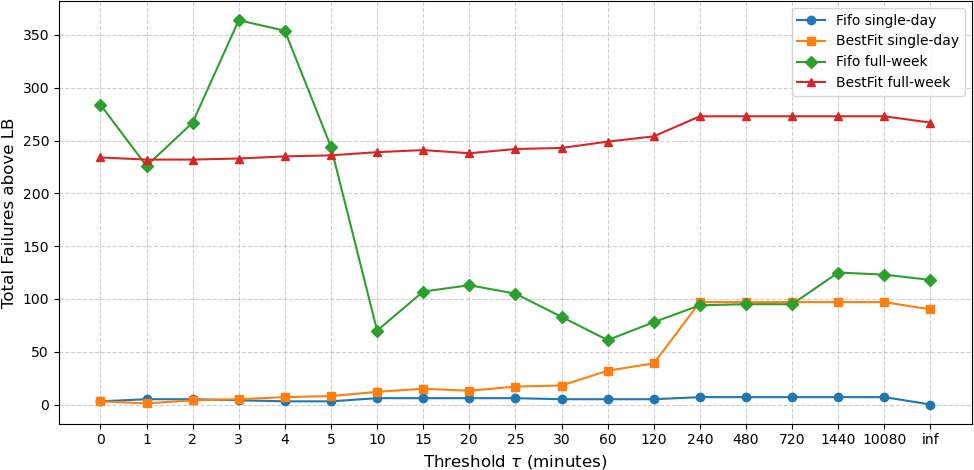}
    \caption{Heuristic performance with different threshold values $\tau$.}
    \label{fig:threshold_results}
\end{figure*}

To determine the optimal configuration for heuristics requiring additional parameters, we evaluate their performance across a range of values. 
Figure \ref{fig:threshold_results} illustrates the failure counts for the Fifo Parker and BestFit Heuristic across different thresholds ($\tau$).
In single-day instances, the performance of Fifo remains stable across the entire range of thresholds (blue), whereas failures for BestFit rise drastically at high threshold values (orange).
In contrast, for four-day instances, BestFit remains relatively consistent (red) while the failure count for Fifo fluctuates significantly (green).
BestFit achieves its minimum failure count at $\tau = 1$ across both single-day and four-day instances, indicating that the algorithm is most effective when lane sharing is restricted to buses with closely spaced departure times.
Conversely, Fifo Parker performs best with a threshold of $\tau = \infty$ for single-day instances and $\tau = 60$ for four-day instances, suggesting that prioritising the placement of arrivals in open lanes is generally beneficial for this algorithm.
Finally, Batch Matcher yields identical results across all tested batch sizes and instance types. 
As the outcomes of Batch Matcher and Greedy Matcher are also the same across all single-day and four-day instances (Tables \ref{tab:result_heur_1day} and \ref{tab:result_heur_5day}), these results suggest that minimising excess energy when matching arrivals and departures may not be a critical factor for minimising failures and ensuring efficient dispatching.

In summary, the evaluation of the single-day instances demonstrates that most of the proposed heuristics are capable of achieving optimal results.
Although performance is less consistent across four-day horizons, the combination of a Matching Heuristic and Fifo Parking remains highly efficient, yielding near-optimal results in the majority of cases.
This suggests that accounting for future departures during the matching and parking processes is a primary requirement for high-quality solutions, though optimising energy usage during the matching process does not appear to be a decisive factor.
It is worth noting, however, that the distribution of bus types in the datasets is significantly uneven.
As shown in Table \ref{tab:bus_types}, fuel types are represented in similar proportions, but there is a considerable disparity regarding vehicle size, as large buses make up the vast majority of the dataset.
Of the $460$ average daily arrivals in single-day instances, less than $3\%$ are small vehicles.
A similar trend is observable for departures and remains consistent across the four-day instances.
This concentration of a single size category likely simplifies the matching process for the heuristics, as a larger pool of available inventory remains feasible for any given departure.
Nevertheless, our results suggest that the proposed heuristics are well-suited for real-time operational use, especially as exact integer programming models remain computationally infeasible for daily depot operations.

\subsection{Eliminating Remaining Failures} \label{sec:remaining_failures}
Aside from the previously discussed elevated failure rates observed on Mondays, a small but consistent number of failures persists across the remaining single-day and four-day instances.
To understand the origin of these remaining failures, we investigate whether these unserved departures are caused by infrastructure constraints, specifically restrictive charging speeds and insufficient parking capacity, or if they are instead unavoidable consequences of the vehicle inventory and input data.
By isolating these operational constraints, we can determine the actual bottlenecks within the depot.

\begin{figure*}[p]
    \centering
    \includegraphics[width=\linewidth]{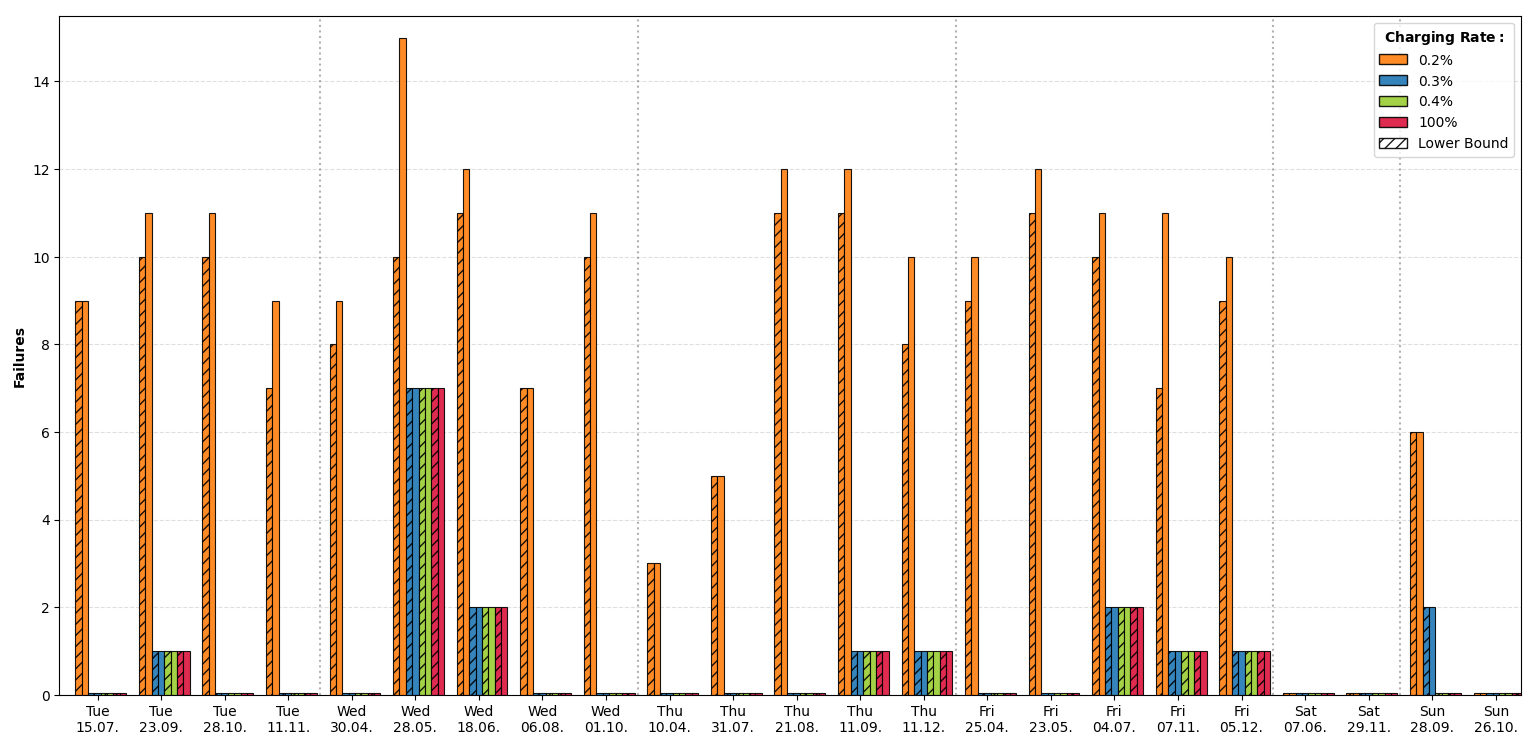}
    \caption{Comparison of failure counts for the lower bound and best performing heuristic with different charging rates across single-day instances (without Mondays).}
    \label{fig:charging_rate_single}
\end{figure*}

\begin{figure*}[p]
    \centering
    \includegraphics[width=\linewidth]{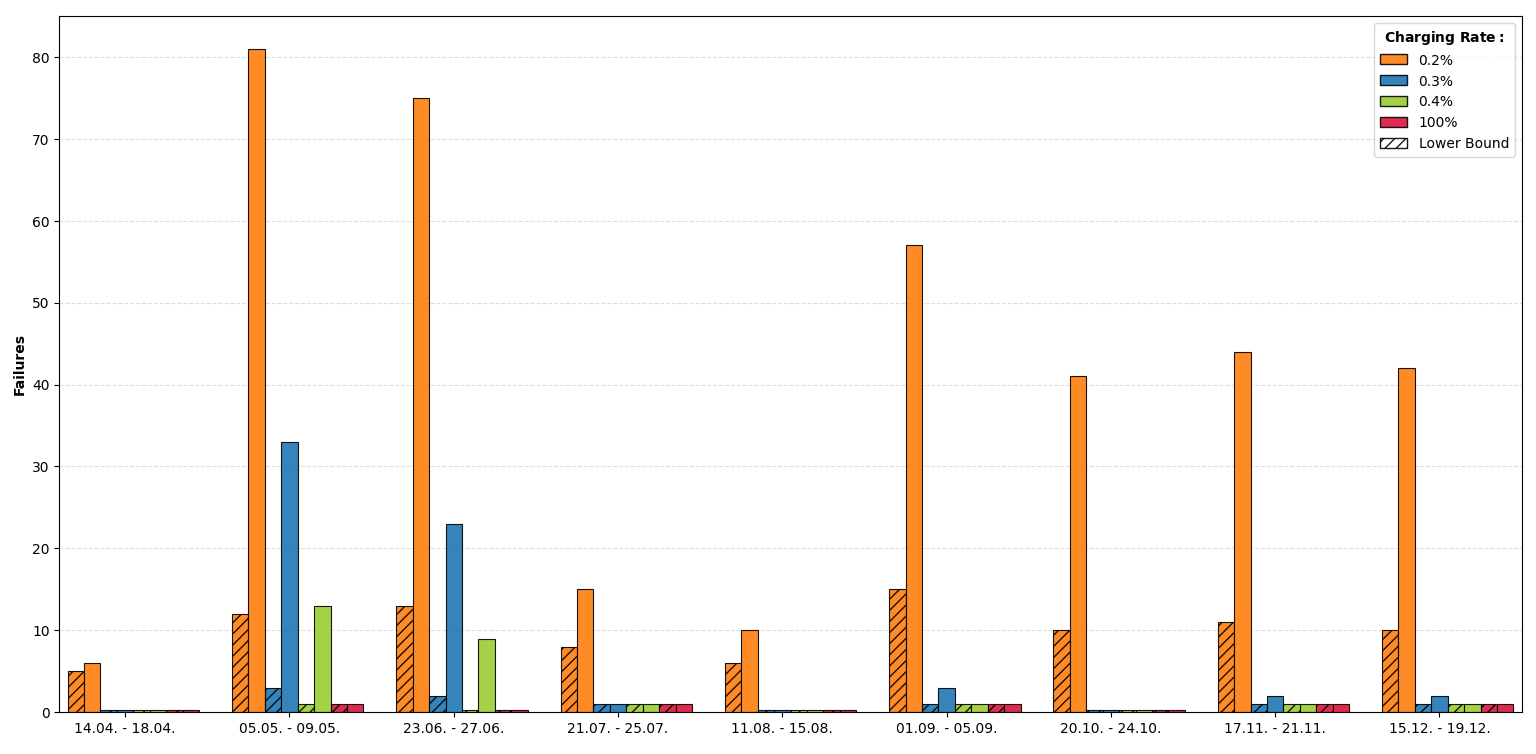}
    \caption{Comparison of failure counts for the lower bound and best performing heuristic with different charging rates across four-day instances.}
    \label{fig:charging_rate_full}
\end{figure*}

\paragraph{Impact of Charging Rates.}
As the initial SoC values and the charging rate are only estimations, we first examine the influence of these parameters to justify our baseline settings.
The evaluation of varying charging rates on single-day instances, shown in Table \ref{tab:charging_rate_single} and Figure \ref{fig:charging_rate_single}, indicates that our selection of $\lambda = 0.3$ is an effective compromise between operational feasibility and realistic constraints.
While a lower charging rate of $\lambda = 0.2$ leads to a significant increase in failures for both the lower bound and the heuristics, the baseline rate of $0.3$ is sufficient to reach the absolute minimum failure count in all but five cases.
Critically, a comparison with the theoretical extreme of $\lambda = 100$ (representing instantaneous charging) confirms that the remaining failures of the lower bound are not related to charging bottlenecks.
In four-day instances, detailed in Table \ref{tab:charging_rate_full} and Figure \ref{fig:charging_rate_full}, the impact of the charging rate is more nuanced. 
While increasing $\lambda$ to $0.4$ yields only marginal improvements to the lower bound, it significantly improves heuristic performance during high-volume weeks. 
This suggests that, although the theoretical optimal solution remains relatively stable beyond a certain charging threshold, higher rates considerably simplify the parking and charging process for the heuristics.
However, even at the theoretical maximum of $\lambda = 100$, no further improvements to the lower bound are observed.
We therefore conclude that while charging speed impacts the difficulty of finding a solution, it is not the bottleneck preventing the elimination of the final residual failures.
\begin{table*}[p]
    \centering
    \setlength{\tabcolsep}{2pt}
    \begin{tabular}
    {@{} ll @{\hspace{1.1em}} rr @{\hspace{1em}} rr @{\hspace{1em}} rr @{\hspace{1em}} rr @{\hspace{1em}} rr @{}}
    \toprule
    \multicolumn{2}{c}{Instance} & \multicolumn{2}{l}{\hspace{2pt}$\lambda = 0.2$} & \multicolumn{2}{l}{\hspace{2pt}$\lambda = 0.3$} & \multicolumn{2}{l}{\hspace{2pt}$\lambda = 0.4$} & \multicolumn{2}{l}{\hspace{2pt}$\lambda = 1.0$} & \multicolumn{2}{l}{\hspace{2pt}$\lambda = 100$} \\ 
    \cmidrule(r){1-2} \cmidrule(r){3-4} \cmidrule(r){5-6} \cmidrule(r){7-8} \cmidrule(r){9-10} \cmidrule(){11-12} 
    Date & Day & LB & H & LB & H & LB & H & LB & H & LB & H \\ 
    \midrule
    10.04. & Thu & 3 & 3 & 0 & 0 & 0 & 0 & 0 & 0 & 0 & 0 \\
    25.04. & Fri & 9 & 10 & 0 & 0 & 0 & 0 & 0 & 0 & 0 & 0 \\
    30.04. & Wed & 8 & 9 & 0 & 0 & 0 & 0 & 0 & 0 & 0 & 0 \\
    \addlinespace[0.3em]
    12.05. & Mon & 110 & 110 & 96 & 96 & 91 & 91 & 84 & 84 & 75 & 75 \\ 
    23.05. & Fri & 11 & 12 & 0 & 0 & 0 & 0 & 0 & 0 & 0 & 0 \\ 
    28.05. & Wed & 10 & 15 & 7 & 7 & 7 & 7 & 7 & 7 & 7 & 7 \\ 
    \addlinespace[0.3em]
    07.06. & Sat & 0 & 0 & 0 & 0 & 0 & 0 & 0 & 0 & 0 & 0 \\ 
    10.06. & Tue & 147 & 147 & 135 & 135 & 131 & 131 & 123 & 123 & 114 & 114 \\ 
    18.06. & Wed & 11 & 12 & 2 & 2 & 2 & 2 & 2 & 2 & 2 & 2 \\ 
    \addlinespace[0.3em]
    04.07. & Fri & 10 & 11 & 2 & 2 & 2 & 2 & 2 & 2 & 2 & 2 \\ 
    15.07. & Tue & 9 & 9 & 0 & 0 & 0 & 0 & 0 & 0 & 0 & 0 \\ 
    31.07. & Thu & 5 & 5 & 0 & 0 & 0 & 0 & 0 & 0 & 0 & 0 \\ 
    \addlinespace[0.3em]
    06.08. & Wed & 7 & 7 & 0 & 0 & 0 & 0 & 0 & 0 & 0 & 0 \\ 
    21.08. & Thu & 11 & 12 & 0 & 0 & 0 & 0 & 0 & 0 & 0 & 0 \\ 
    25.08. & Mon & 109 & 109 & 97 & 97 & 90 & 90 & 84 & 84 & 75 & 75 \\ 
    \addlinespace[0.3em]
    11.09. & Thu & 11 & 12 & 1 & 1 & 1 & 1 & 1 & 1 & 1 & 1 \\ 
    23.09. & Tue & 10 & 11 & 1 & 1 & 1 & 1 & 1 & 1 & 1 & 1 \\ 
    28.09. & Sun & 6 & 6 & 2 & 2 & 0 & 0 & 0 & 0 & 0 & 0 \\ 
    \addlinespace[0.3em]
    01.10. & Wed & 10 & 11 & 0 & 0 & 0 & 0 & 0 & 0 & 0 & 0 \\ 
    26.10. & Sun & 0 & 0 & 0 & 0 & 0 & 0 & 0 & 0 & 0 & 0 \\ 
    28.10. & Tue & 10 & 11 & 0 & 0 & 0 & 0 & 0 & 0 & 0 & 0 \\ 
    \addlinespace[0.3em]
    07.11. & Fri & 7 & 11 & 1 & 1 & 1 & 1 & 1 & 1 & 1 & 1 \\ 
    11.11. & Tue & 7 & 9 & 0 & 0 & 0 & 0 & 0 & 0 & 0 & 0 \\ 
    29.11. & Sat & 0 & 0 & 0 & 0 & 0 & 0 & 0 & 0 & 0 & 0 \\ 
    \addlinespace[0.3em]
    05.12. & Fri & 9 & 10 & 1 & 1 & 1 & 1 & 1 & 1 & 1 & 1 \\ 
    11.12. & Thu & 8 & 10 & 1 & 1 & 1 & 1 & 1 & 1 & 1 & 1 \\ 
    15.12. & Mon & 108 & 108 & 98 & 98 & 92 & 92 & 85 & 85 & 75 & 75 \\ 
    \bottomrule
    \end{tabular}
    \caption{Comparison of failure counts for the lower bound (LB) and best performing heuristic (H) with different charging rates $\lambda$ across single-day instances.}
    \label{tab:charging_rate_single}
\end{table*}
\begin{table*}[p]
    \centering
    \setlength{\tabcolsep}{2pt}
    \begin{tabular}
    {@{} c @{\hspace{1.2em}} *{4}{w{r}{1.3em} w{r}{1.4em} @{\hspace{1em}}} w{r}{1.4em} w{r}{1.3em} @{}}
    \toprule
     & 
    \multicolumn{2}{l}{\hspace{1pt}$\lambda = 0.2$} & 
    \multicolumn{2}{l}{\hspace{1pt}$\lambda = 0.3$} & 
    \multicolumn{2}{l}{\hspace{1pt}$\lambda = 0.4$} & 
    \multicolumn{2}{l}{\hspace{1pt}$\lambda = 1.0$} & 
    \multicolumn{2}{l}{\hspace{1pt}$\lambda = 100$} \\ 
    
    \cmidrule(l{0.5pt}r{7pt}){2-3} 
    \cmidrule(l{0.5pt}r{7pt}){4-5} 
    \cmidrule(l{0.5pt}r{7pt}){6-7} 
    \cmidrule(l{0.5pt}r{7pt}){8-9} 
    \cmidrule(l{0.5pt}){10-11} 
    
    Instance & LB & H & LB & H & LB & H & LB & H & LB & H \\ 
    \midrule
    14.04.--18.04. & 5 & 6 & 0 & 0 & 0 & 0 & 0 & 0 & 0 & 0 \\
    05.05.--09.05. & 12 & 81 & 3 & 33 & 1 & 13 & 1 & 1 & 1 & 1 \\
    23.06.--27.06. & 13 & 75 & 2 & 23 & 0 & 9 & 0 & 0 & 0 & 0 \\
    21.07.--25.07. & 8 & 15 & 1 & 1 & 1 & 1 & 1 & 1 & 1 & 1 \\
    11.08.--15.08. & 6 & 10 & 0 & 0 & 0 & 0 & 0 & 0 & 0 & 0 \\
    01.09.--05.09. & 15 & 57 & 1 & 3 & 1 & 1 & 1 & 1 & 1 & 1 \\
    20.10.--24.10. & 10 & 41 & 0 & 0 & 0 & 0 & 0 & 0 & 0 & 0 \\
    17.11.--21.11. & 11 & 44 & 1 & 2 & 1 & 1 & 1 & 1 & 1 & 1 \\
    15.12.--19.12. & 10 & 42 & 1 & 2 & 1 & 1 & 1 & 1 & 1 & 1 \\
    \bottomrule
    \end{tabular}
    \caption{Comparison of failure counts for the lower bound (LB) and best performing heuristic (H) with different charging rates $\lambda$ across four-day instances.}
    \label{tab:charging_rate_full}
\end{table*}

\begin{figure*}[p]
    \centering
    \includegraphics[width=\linewidth]{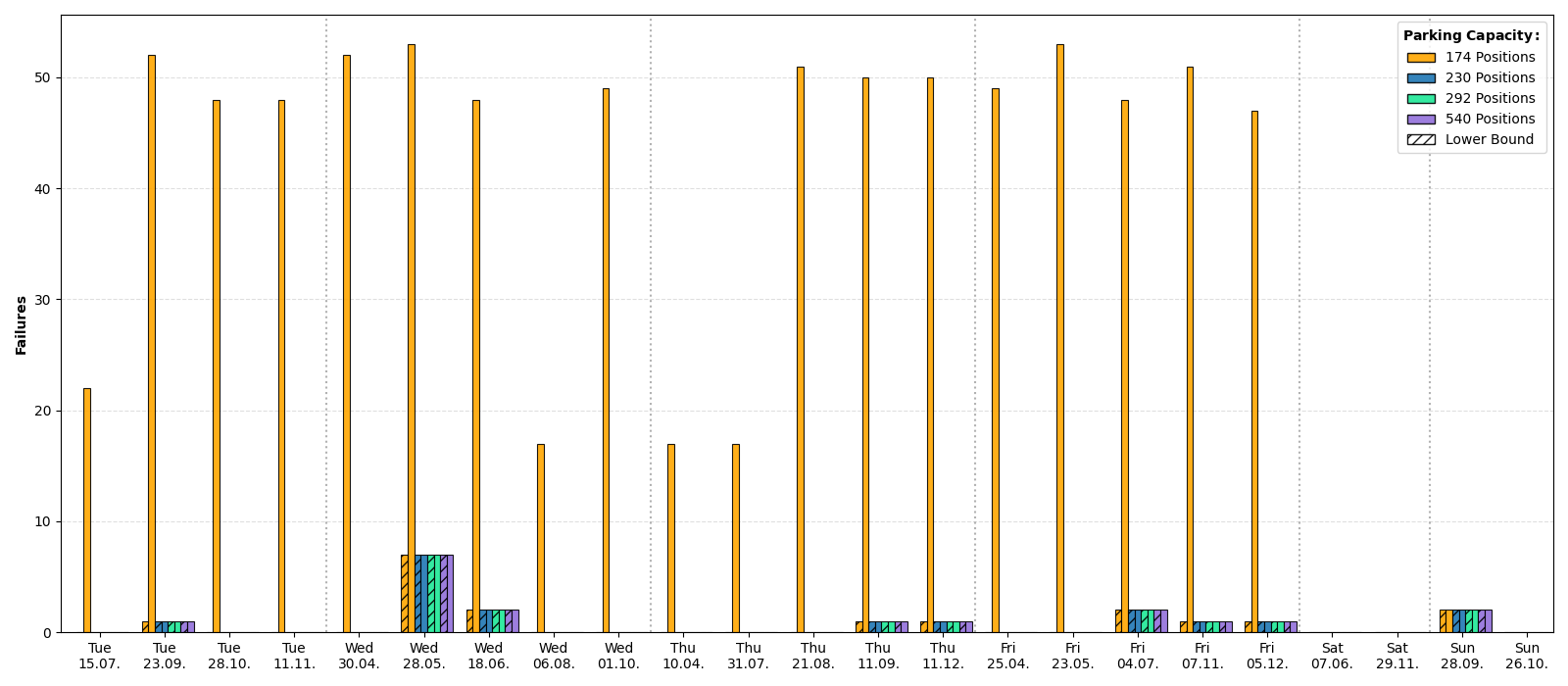}
    \caption{Comparison of failure counts for the lower bound and best performing heuristic with different parking capacities across single-day instances (without Mondays).}
    \label{fig:parking_spots_single}
\end{figure*}

\begin{figure*}[p]
    \centering
    \includegraphics[width=\linewidth]{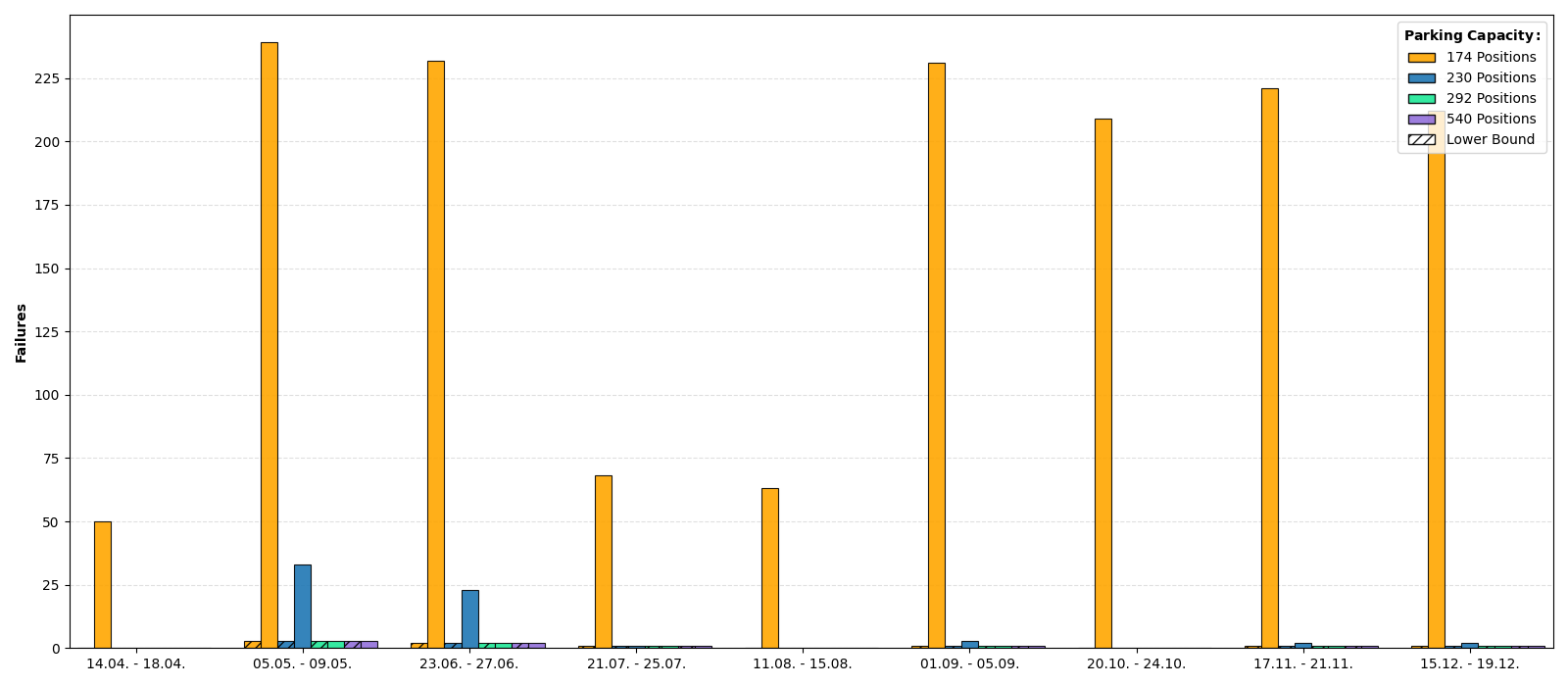}
    \caption{Comparison of failure counts for the lower bound and best performing heuristic with different parking capacities across four-day instances.}
    \label{fig:parking_spots_full}
\end{figure*}

\paragraph{Impact of Parking Capacity.}
To determine whether insufficient physical parking space is the limiting factor, we evaluate the model under varying parking capacities.
Although depot capacity is fixed in reality, this analysis allows us to isolate spatial constraints from inventory constraints.
Using the real-world baseline of $P = 230$ positions across $42$ lanes, we scaled the depot capacity by removing and adding lanes evenly across all capacity categories, resulting in a range from $P = 174\ (-24\%)$ to $P = 540\ (+135\%)$.
Despite a massive increase in total parking spots, the single-day results for the lower bound remain entirely identical across all instances, as summarised in Table \ref{tab:parking_spots_single} and Figure \ref{fig:parking_spots_single}.
Notably, even a $24\%$ reduction in capacity ($P = 174$) does not impact the lower bound. 
However, heuristic performance is sensitive to these constraints.
At $P = 174$, the heuristics produce approximately $50$ additional failures in most instances, whereas at the baseline of $P = 230$, they consistently match the lower bound.
A similar trend is observed in the four-day instances, detailed in Table \ref{tab:parking_spots_full} and Figure \ref{fig:parking_spots_full}.
The lower bound remains entirely unaffected by capacity changes, further confirming that physical space is not the root cause of the residual failures.
Conversely, the heuristics struggle with tighter parking capacity over an extended time horizon.
While the reduced capacity of $P = 174$ leads to roughly $200$ additional failures (averaging $50$ per day), a moderate increase to $P = 292\ (+27\%)$ is sufficient for the heuristics to reach the lower bound in every instance.

Our analysis of energy and capacity constraints demonstrates that neither ``infinite'' charging speed nor ``infinite'' parking capacity can eliminate the residual failures of the lower bound.
While increasing these resources significantly aids the heuristics in finding valid solutions, the theoretical floor remains unchanged.
Consequently, we conclude that the remaining failures, particularly those observed on Mondays, are not caused by operational bottlenecks or inadequate algorithmic performance, but rather originate from the data itself.
Most likely, they are the result of vehicle type mismatches in the input data, where the specific arriving bus types do not fully match the bus types required for the scheduled departures.


\section{Conclusion and Future Work} \label{chap:conclusion}

In this work, we explore strategies for the parking and dispatching of buses in modern bus depots by minimising \textit{failures}, which occur when scheduled departures remain unserved due to the absence of a suitable vehicle at the time of departure. Our evaluation on real-world datasets from a German public transport company demonstrates that the proposed heuristics prove highly effective, consistently achieving optimal or near-optimal results.
Notably, the persistence of failures even when resource constraints are removed suggests that these occurrences are inherent to the input data, resulting from structural mismatches in vehicle types rather than depot or energy limitations.

While our experiments demonstrate that the proposed heuristics perform well under realistic operating conditions, several limitations remain. First, our evaluation relies on reconstructed operational attributes, such as state-of-charge values and the initial depot configuration, because these data were unavailable in the real-world dataset. Future work should validate the algorithms on more comprehensive datasets that provide these measurements directly. Second, our evaluation is based on data from a single public transport operator. Assessing the heuristics on additional depots with different layouts, fleet compositions, and operational practices would provide stronger evidence of their generality.

Furthermore, our model deliberately abstracts away several operational aspects in order to focus on the dispatching problem. Extending it to incorporate maintenance scheduling, charging costs, and other operational constraints would provide a more faithful representation of modern electric bus depots. Finally, depot operations are inherently dynamic, with delays and unexpected disruptions requiring dispatching decisions to be revised continuously. Evaluating the robustness of the proposed heuristics under simulated delays and other operational disturbances is therefore an important direction for future research.

\begin{table*}[p]
    \centering
    \setlength{\tabcolsep}{2pt}
    \begin{tabular}{@{} ll @{\hspace{1.1em}} rr @{\hspace{1em}} rr @{\hspace{1em}} rr @{\hspace{1em}} rr @{\hspace{1em}} rr @{}}
    \toprule
    \multicolumn{2}{c}{Instance} & \multicolumn{2}{l}{\hspace{1pt}$P = 174$} & \multicolumn{2}{l}{\hspace{1pt}$P = 230$} & \multicolumn{2}{l}{\hspace{1pt}$P = 292$} & \multicolumn{2}{l}{\hspace{1pt}$P = 354$} & \multicolumn{2}{l}{\hspace{1pt}$P = 540$} \\ 
    \cmidrule(r){1-2} \cmidrule(r){3-4} \cmidrule(r){5-6} \cmidrule(r){7-8} \cmidrule(r){9-10} \cmidrule(){11-12} 
    Date & Day & LB & H & LB & H & LB & H & LB & H & LB & H \\ 
    \midrule
    10.04. & Thu & 0 & 17 & 0 & 0 & 0 & 0 & 0 & 0 & 0 & 0 \\
    25.04. & Fri & 0 & 49 & 0 & 0 & 0 & 0 & 0 & 0 & 0 & 0 \\
    30.04. & Wed & 0 & 52 & 0 & 0 & 0 & 0 & 0 & 0 & 0 & 0 \\
    \addlinespace[0.3em]
    12.05. & Mon & 96 & 96 & 96 & 96 & 96 & 96 & 96 & 96 & 96 & 96 \\
    23.05. & Fri & 0 & 53 & 0 & 0 & 0 & 0 & 0 & 0 & 0 & 0 \\
    28.05. & Wed & 7 & 53 & 7 & 7 & 7 & 7 & 7 & 7 & 7 & 7 \\
    \addlinespace[0.3em]
    07.06. & Sat & 0 & 0 & 0 & 0 & 0 & 0 & 0 & 0 & 0 & 0 \\
    10.06. & Tue & 135 & 135 & 135 & 135 & 135 & 135 & 135 & 135 & 135 & 135 \\
    18.06. & Wed & 2 & 48 & 2 & 2 & 2 & 2 & 2 & 2 & 2 & 2 \\
    \addlinespace[0.3em]
    04.07. & Fri & 2 & 48 & 2 & 2 & 2 & 2 & 2 & 2 & 2 & 2 \\
    15.07. & Tue & 0 & 22 & 0 & 0 & 0 & 0 & 0 & 0 & 0 & 0 \\
    31.07. & Thu & 0 & 17 & 0 & 0 & 0 & 0 & 0 & 0 & 0 & 0 \\
    \addlinespace[0.3em]
    06.08. & Wed & 0 & 17 & 0 & 0 & 0 & 0 & 0 & 0 & 0 & 0 \\
    21.08. & Thu & 0 & 51 & 0 & 0 & 0 & 0 & 0 & 0 & 0 & 0 \\
    25.08. & Mon & 97 & 97 & 97 & 97 & 97 & 97 & 97 & 97 & 97 & 97 \\
    \addlinespace[0.3em]
    11.09. & Thu & 1 & 50 & 1 & 1 & 1 & 1 & 1 & 1 & 1 & 1 \\
    23.09. & Tue & 1 & 52 & 1 & 1 & 1 & 1 & 1 & 1 & 1 & 1 \\
    28.09. & Sun & 2 & 2 & 2 & 2 & 2 & 2 & 2 & 2 & 2 & 2 \\
    \addlinespace[0.3em]
    01.10. & Wed & 0 & 49 & 0 & 0 & 0 & 0 & 0 & 0 & 0 & 0 \\
    26.10. & Sun & 0 & 0 & 0 & 0 & 0 & 0 & 0 & 0 & 0 & 0 \\
    28.10. & Tue & 0 & 48 & 0 & 0 & 0 & 0 & 0 & 0 & 0 & 0 \\
    \addlinespace[0.3em]
    07.11. & Fri & 1 & 51 & 1 & 1 & 1 & 1 & 1 & 1 & 1 & 1 \\
    11.11. & Tue & 0 & 48 & 0 & 0 & 0 & 0 & 0 & 0 & 0 & 0 \\
    29.11. & Sat & 0 & 0 & 0 & 0 & 0 & 0 & 0 & 0 & 0 & 0 \\
    \addlinespace[0.3em]
    05.12. & Fri & 1 & 47 & 1 & 1 & 1 & 1 & 1 & 1 & 1 & 1 \\
    11.12. & Thu & 1 & 50 & 1 & 1 & 1 & 1 & 1 & 1 & 1 & 1 \\
    15.12. & Mon & 98 & 98 & 98 & 98 & 98 & 98 & 98 & 98 & 98 & 98 \\
    \bottomrule
    \end{tabular}
    \caption{Comparison of failure counts for the lower bound (LB) and best performing heuristic (H) with different parking capacities $P$ across single-day instances.}
    \label{tab:parking_spots_single}
\end{table*}
\begin{table*}[p]
    \centering
    \setlength{\tabcolsep}{2pt}
    \begin{tabular}
    {@{} c @{\hspace{1.2em}} *{4}{w{r}{1.3em} w{r}{1.4em} @{\hspace{1em}}} w{r}{1.4em} w{r}{1.3em} @{}}
    \toprule
    &
    \multicolumn{2}{l}{$P = 174$} & 
    \multicolumn{2}{l}{$P = 230$} & 
    \multicolumn{2}{l}{$P = 292$} & 
    \multicolumn{2}{l}{$P = 354$} & 
    \multicolumn{2}{l}{$P = 540$} \\ 
    
    \cmidrule(l{0.5pt}r{7pt}){2-3} 
    \cmidrule(l{0.5pt}r{7pt}){4-5} 
    \cmidrule(l{0.5pt}r{7pt}){6-7} 
    \cmidrule(l{0.5pt}r{7pt}){8-9} 
    \cmidrule(l{0.5pt}){10-11}
    
    Instance & LB & H & LB & H & LB & H & LB & H & LB & H \\ 
    \midrule
    14.04.--18.04. & 0 & 50 & 0 & 0 & 0 & 0 & 0 & 0 & 0 & 0 \\
    05.05.--09.05. & 3 & 239 & 3 & 33 & 3 & 3 & 3 & 3 & 3 & 3 \\
    23.06.--27.06. & 2 & 232 & 2 & 23 & 2 & 2 & 2 & 2 & 2 & 2 \\
    21.07.--25.07. & 1 & 68 & 1 & 1 & 1 & 1 & 1 & 1 & 1 & 1 \\
    11.08.--15.08. & 0 & 63 & 0 & 0 & 0 & 0 & 0 & 0 & 0 & 0 \\
    01.09.--05.09. & 1 & 231 & 1 & 3 & 1 & 1 & 1 & 1 & 1 & 1 \\
    20.10.--24.10. & 0 & 209 & 0 & 0 & 0 & 0 & 0 & 0 & 0 & 0 \\
    17.11.--21.11. & 1 & 221 & 1 & 2 & 1 & 1 & 1 & 1 & 1 & 1 \\
    15.12.--19.12. & 1 & 212 & 1 & 2 & 1 & 1 & 1 & 1 & 1 & 1 \\
    \bottomrule
    \end{tabular}
    \caption{Comparison of failure counts for the lower bound (LB) and best performing heuristic (H) with different parking capacities $P$ across four-day instances.}
    \label{tab:parking_spots_full}
\end{table*}

\bibliography{aaai2027}

\end{document}